\documentclass[11pt,a4paper]{article}
\usepackage[T1]{fontenc}
\usepackage{lmodern,amsmath,amssymb,amsthm,mathtools}
\usepackage[margin=28mm]{geometry}
\usepackage{microtype}
\usepackage{authblk}
\usepackage[hidelinks]{hyperref}
\hypersetup{pdfauthor={Dongjing Ma, Peihe Wang, Hua Zhu},pdftitle={The C(p')-Regularity Conjecture at Large Exponents},pdfsubject={Mathematical research preprint},pdfkeywords={p-Laplacian, C(p')-regularity conjecture, Liouville rigidity, optimal regularity}}
\usepackage{enumitem}

\numberwithin{equation}{section}
\allowdisplaybreaks[2]
\newtheorem{theorem}{Theorem}[section]
\newtheorem{lemma}[theorem]{Lemma}
\newtheorem{proposition}[theorem]{Proposition}
\newtheorem{corollary}[theorem]{Corollary}
\theoremstyle{remark}\newtheorem{remark}[theorem]{Remark}
\newcommand{\R}{\mathbb R}
\newcommand{\osc}{\operatorname{osc}}
\newcommand{\tr}{\operatorname{tr}}
\newcommand{\diver}{\operatorname{div}}
\newcommand{\op}{\mathrm{op}}
\newcommand{\F}{\mathcal F}
\newcommand{\A}{\mathcal A}
\newcommand{\G}{\mathcal G}

\newcommand{\norm}[1]{\left\lVert #1\right\rVert}

\title{The $C^{p'}$-Regularity Conjecture at Large Exponents}
\author[1]{Dongjing Ma\thanks{E-mail: \href{mailto:3261019581@qq.com}{3261019581@qq.com}}}
\author[1]{Peihe Wang\thanks{E-mail: \href{mailto:peihewang@hotmail.com}{peihewang@hotmail.com}}}
\author[2]{Hua Zhu\thanks{E-mail: \href{mailto:zhuhmaths@mail.ustc.edu.cn}{zhuhmaths@mail.ustc.edu.cn}}}

\affil[1]{School of Mathematical Sciences, Qufu Normal University, Qufu 273165, Shandong Province, People's Republic of China}
\affil[2]{School of Mathematics and Physics, Southwest University of Science and Technology, Mianyang 621010, Sichuan Province, People's Republic of China}

\date{}
\begin{document}
\maketitle
\begin{abstract}
For every dimension $n\ge3$ and each fixed $B>0$, we establish a Liouville theorem for entire $p$-harmonic functions of growth at most $1+B/(p-1)$ when $p$ is sufficiently large in terms of $n$ and $B$. Every such function is affine. The proof uses a normalization of the growth, comparison with radial $p$-harmonic functions and oscillation estimates after anisotropic rescaling. A matrix factorization on a growing range of gradients allows us to apply doubling of variables at noncritical points. This yields the gradient estimate needed for the rigidity theorem without taking an infinity-harmonic limit. A separate blow-up argument at fixed $p$ transfers the rigidity result to the inhomogeneous $p$-Laplace equation with locally bounded forcing. In particular, every weak solution is locally $C^{1,1/(p-1)}$ for $p\ge p_0(n)>2$, with a sharp exponent for bounded forcing.
\end{abstract}

\section{Introduction and main results}
Let $\Omega\subset\R^n$ be open and let $p>2$. Set $p'=p/(p-1)$. We study weak solutions of the scalar equation
\begin{equation}\label{1.1}
 -\Delta_p u=f\in L^\infty_{\rm loc}(\Omega),
\end{equation}
where
\[
 \Delta_p u=\diver(|Du|^{p-2}Du).
\]
The operator degenerates at points where $Du=0$. Classical interior estimates give local $C^{1,\alpha}$ regularity for some $\alpha=\alpha(n,p)>0$. The optimal exponent for bounded forcing cannot exceed $1/(p-1)$. Indeed, $u(x)=|x|^{p'}$ has constant $p$-Laplacian, and its gradient is not H\"older continuous at the origin with any larger exponent. The question is whether this example gives the optimal regularity for all solutions.

\medskip
\noindent\textbf{The $C^{p'}$-regularity conjecture.}
For every $n\ge2$ and $p>2$, every weak solution $u\in W^{1,p}_{\rm loc}(\Omega)$ of \eqref{1.1} satisfies
\[
 u\in C^{p'}_{\rm loc}(\Omega)=C^{1,1/(p-1)}_{\rm loc}(\Omega).
\]
Here $C^{p'}$ denotes the H\"older space of noninteger order $p'\in(1,2)$. At $p=2$, a bounded right-hand side need not give a Lipschitz gradient, so the conjecture concerns only $p>2$.

Between 1968 and 1984, Ural'tseva \cite{uraltseva}, Uhlenbeck \cite{uhlenbeck}, Evans \cite{evans}, DiBenedetto \cite{dib}, Lewis \cite{lewis} and Tolksdorf \cite{tolk} established interior H\"older continuity of gradients for $p$-harmonic functions and broader classes of degenerate elliptic equations and systems. The resulting interior estimates in the scalar case give a positive gradient H\"older exponent in terms of the dimension and structural parameters, but do not in general identify its optimal value.

In 1989, Iwaniec and Manfredi \cite{iwaniecmanfredi} determined the sharp gradient H\"older exponent for planar $p$-harmonic functions. For $p>2$, it is
\[
 \alpha_*(2,p)=\frac16\left(\frac{p}{p-1}+\sqrt{1+\frac{14}{p-1}+\frac{1}{(p-1)^2}}\right)
 >\frac{1}{p-1}.
\]
Their analysis uses planar quasiregular mappings and the hodograph transformation. For the inhomogeneous problem, one needs a uniform interior estimate, not just regularity of individual homogeneous solutions. The discussion in \cite[Section~2]{plane} distinguishes the sharp exponent from the available quantitative estimate. In 2005, Baernstein II and Kovalev \cite{baernstein} improved the quantitative H\"older estimates for quasiregular gradient mappings. For planar $p$-harmonic functions, these estimates give a uniform interior gradient H\"older estimate at an exponent strictly larger than $1/(p-1)$ (see \cite[Proposition~2]{plane}). This strict gap allows one to transfer homogeneous regularity to the inhomogeneous problem.

Ara\'ujo, Ricarte and Teixeira \cite{art} developed gradient estimates near critical points for a class of degenerate equations in nondivergence form. Their paper appeared online in 2014 and in print in 2015. In 2017, Ara\'ujo, Teixeira and Urbano proved the planar $C^{p'}$-regularity conjecture for all $p>2$ \cite[Theorem~1, amended version]{plane}. They combined $p$-harmonic approximation with iterative oscillation estimates near critical points and estimates away from the critical set. Lindgren and Lindqvist \cite{lindgren} obtained sharp planar gradient estimates for forcing in $L^q$ with $2<q<\infty$.

In higher dimensions, the planar complex-variable arguments have no direct counterpart. Ara\'ujo, Teixeira and Urbano \cite{atu} proved sharp estimates for restricted classes, including radial solutions, and established a regularity transfer principle. Consider a rescaling-stable class defined by a $C^1$-closed property. If the corresponding $p$-harmonic class admits uniform gradient H\"older estimates at an exponent strictly greater than $1/(p-1)$, their theorem gives the endpoint affine approximation at the center \cite[Theorem~2]{atu}. In 2020, Pimentel, Rampasso and Santos \cite{pimentel} proved local $C^{1,\alpha}$ estimates for any prescribed $\alpha\in(0,1)$ when $p>2$ is sufficiently close to $2$. The neighborhood depends on $n$ and $\alpha$. Since the endpoint exponent $1/(p-1)$ varies with $p$, this result alone does not give the endpoint estimate. Da Silva \cite{dasilva} subsequently gave an alternative proof of the planar conjecture using a priori estimates.

In their September 2026 preprint, Lee and Lee \cite[Theorem~1.2]{lee} prove the endpoint estimate in every dimension $n\ge2$ for $2<p<2+\varepsilon_n$, with $\varepsilon_n>0$ depending only on $n$. Their proof uses compactness, rigidity of harmonic limits and a quantitative improvement of gradient excess decay. They also determine the first-order asymptotics of the optimal homogeneous gradient H\"older exponent as $p\to2^+$ \cite[Corollary~1.4]{lee}.

We study the large-$p$ regime in dimension $n\ge3$. The first result excludes nonaffine entire $p$-harmonic functions with prescribed near-linear growth. Its proof uses estimates at finite $p$. The second result follows by rescaling solutions of the inhomogeneous equation at a fixed exponent.

\begin{theorem}[Growth rigidity]\label{thm:1.1}
Fix $n\ge3$ and $B>0$. There exists $p_0(n,B)>2$ such that, whenever $p\ge p_0(n,B)$, an entire weak $p$-harmonic function satisfying the following bound for some finite $C>0$
\begin{equation}\label{1.2}
 |u(x)|\le C(1+|x|^{1+B/(p-1)})\qquad(x\in\R^n)
\end{equation}
is affine.
\end{theorem}

\begin{theorem}[$C^{p'}$-regularity at large exponents]\label{thm:1.2}
Let $n\ge3$ and let $\Omega\subset\R^n$ be open. There exists $p_0(n)>2$ such that every weak solution $u\in W^{1,p}_{\rm loc}(\Omega)$ of \eqref{1.1} belongs to $C^{1,1/(p-1)}_{\rm loc}(\Omega)$ whenever $p\ge p_0(n)$. If $u$ is a weak solution of \eqref{1.1} in $B_1$, then
\begin{equation}\label{1.3}
 \norm{u}_{C^{1,1/(p-1)}(B_{1/2})}\le C_{n,p}\left(\norm{u}_{L^\infty(B_1)}+\norm{f}_{L^\infty(B_1)}^{1/(p-1)}\right).
\end{equation}
The estimate holds whenever its right-hand side is finite. The exponent is sharp for bounded forcing.
\end{theorem}

We prove Theorem~\ref{thm:1.1} first. Lemma~\ref{thm:3.1} reduces the problem to a normalized solution whose gradient is small at the origin. Theorem~\ref{thm:4.1} bounds its anisotropic correction, and Section~\ref{5} controls the oscillation on a range of scales depending on $p$. In Section~\ref{6}, we use this estimate in a doubling-of-variables argument to show that the last component of the gradient is close to one. This contradicts the normalization and proves rigidity in Section~\ref{7}. Finally, Section~\ref{8} establishes Theorem~\ref{thm:1.2} and a consequence for homogeneous equations. The proof does not yield an optimized numerical threshold for $p_0(n)$.
\section{Notation and classical inputs}\label{2}
Unless stated otherwise, assume $n\ge3$ and $p>2$. Write $m=n-1$ and decompose $x=(x',x_n)$, with $x'\in\R^m$ and $x_n\in\R$. The last coordinate vector is $e_n=(0,\ldots,0,1)$. We use
\[
 D_{x'}=(\partial_{x_1},\ldots,\partial_{x_m}),\qquad
 \Delta_{x'}=\sum_{i=1}^m\partial_{x_i}^2.
\]
We write $\partial_n=\partial_{x_n}$ and denote by $D_{x'}^2$ the Hessian in the first $m$ variables. Derivatives in rescaled variables carry the corresponding subscripts, such as $D_{z'}$ and $D_{y'}$. For a vector $P\in\R^n$ and a symmetric matrix $X\in\R^{n\times n}$, use the block notation
\[
 P=(P_{x'},P_n),\qquad
 X=\begin{pmatrix}
 X_{x'x'}&X_{x'x_n}\\
 X_{x_nx'}&X_{x_nx_n}
 \end{pmatrix}.
\]
Here $P_{x'}\in\R^m$, $P_n\in\R$, $X_{x'x'}$ is the leading $m\times m$ block and $X_{x_nx'}=X_{x'x_n}^T$. These labels refer to coordinate positions, including after rescaling.

Let $B_r(x)$ denote a Euclidean ball and write $B_r=B_r(0)$. In a product with an interval, $B_r$ denotes a ball in $\R^m$. For a function $g$ on a set $E$ of positive finite measure, we write
\[
 g_E=\frac1{|E|}\int_E g,\qquad
 \osc_E g=\sup_{x,y\in E}|g(x)-g(y)|.
\]
The mean is used for integrable functions and the oscillation for continuous functions. We use the Euclidean norm for vectors, $\norm{X}_{\op}$ for the operator norm and $\norm{X}_F$ for the Frobenius norm. The matrix inner product is $A\cdot X=\tr(A^TX)$. The constant $C$ may vary between estimates, with its dependence specified where needed. Put $\log_+s=\max\{\log s,0\}$ for $s>0$.

Set $A_p(\xi)=|\xi|^{p-2}\xi$. A weak solution of \eqref{1.1} is a function $u\in W^{1,p}_{\rm loc}(\Omega)$ satisfying
\[
 \int_\Omega A_p(Du)\cdot D\psi=\int_\Omega f\psi
 \qquad(\psi\in C_c^\infty(\Omega)).
\]
The classical regularity result \ref{C1} below provides continuous representatives of $u$ and $Du$, which we use throughout. In particular, the supremum of a continuous function on a ball equals the supremum on its closure if the function is defined on a neighborhood of the closed ball.

\begin{enumerate}[label=(C\arabic*)]
\item\label{C1} Scalar weak solutions with locally bounded forcing are locally bounded and have interior $C^{1,\beta}$ regularity for some $\beta=\beta(n,p)\in(0,1)$. If $u$ and $f$ are bounded on $B_R=B_R(x_c)$, then for every $c\in\R$ the following estimate holds.
\begin{equation}\label{2.1}
 \norm{Du}_{L^\infty(B_{R/2})}+R^\beta[Du]_{C^\beta(B_{R/2})}
 \le C_{n,p}\left(R^{-1}\norm{u-c}_{L^\infty(B_R)}+(R\norm f_{L^\infty(B_R)})^{1/(p-1)}\right).
\end{equation}
For $p<n$ and $p=n$, local boundedness follows from Serrin's Theorems~1 and~2, respectively \cite{serrin}. In his structural conditions one may take the principal flux to be $A_p$, the coercivity coefficient to be one, the lower-order coefficients involving $u$ and $Du$ to be zero, and the forcing coefficient to be $|f|$. On every compactly contained ball, $|f|$ belongs to all finite Lebesgue spaces. For $p>n$, Morrey's inequality \cite[Theorem~7.17]{gt} gives local boundedness. Tolksdorf's interior estimate \cite[Theorem~1]{tolk} then controls the gradient of a bounded solution. See also DiBenedetto \cite{dib} for interior regularity and Lieberman \cite{lieberman} for boundary regularity.

To obtain \eqref{2.1}, set
\[
 a_0=\norm{u-c}_{L^\infty(B_R)}
       +R^{p/(p-1)}\norm f_{L^\infty(B_R)}^{1/(p-1)}.
\]
If $a_0=0$, then $u=c$ on $B_R$ and \eqref{2.1} is immediate. Otherwise set $v(x)=(u(x_c+Rx)-c)/a_0$. Changing variables in the weak formulation gives
\[
 Dv(x)=\frac{R}{a_0}Du(x_c+Rx),\qquad
 -\Delta_pv(x)=R^pa_0^{1-p} f(x_c+Rx).
\]
The rescaled solution and forcing both have $L^\infty(B_1)$ norm at most one. The flux $A_p$ satisfies the ellipticity and growth hypotheses of \cite[Theorem~1]{tolk} with degeneracy parameter zero. Indeed, for $\xi\ne0$ and $\zeta\in\R^n$, 
\begin{gather*}
 |\xi|^{p-2}|\zeta|^2\le\zeta^T DA_p(\xi)\zeta\le(p-1)|\xi|^{p-2}|\zeta|^2,\\
 |A_p(\xi)|=|\xi|^{p-1}.
\end{gather*}
 The flux is independent of the spatial and scalar arguments, and the normalized forcing is bounded by one. Serrin's interior H\"older estimate (\cite[Theorem~8]{serrin} for $p\le n$) gives a uniform preliminary H\"older bound on fixed smaller balls. For $p>n$ the same preliminary bound follows from the local energy estimate and Morrey's inequality. To see the energy bound, test the normalized equation with $v\zeta^p$ (admissible by density in $W^{1,p}_0$), where $0\le\zeta\le1$ is a smooth compactly supported cutoff. The weak equation gives
\begin{align*}
 \int \zeta^p|Dv|^p
 &\le p\int \zeta^{p-1}|Dv|^{p-1}|v||D\zeta|\\
 &\quad+\int |v|\zeta^p.
\end{align*}
Young's inequality then gives
\[
 \int \zeta^p|Dv|^p\le C_p\int |v|^p|D\zeta|^p+2\int |v|\zeta^p\le C(n,p,\zeta).
\]
Choose the cutoff to be one on a fixed smaller ball. Morrey's inequality supplies the required bound there when $p>n$. Applying Tolksdorf's theorem on balls compactly contained in $B_1$ and covering $B_{1/2}$ gives $\norm{Dv}_{L^\infty(B_{1/2})}+[Dv]_{C^\beta(B_{1/2})}\le C_{n,p}$. Rescaling the gradient and its seminorm gives \eqref{2.1}. Both $\beta$ and $C_{n,p}$ may depend on $p$.

\item\label{C2} A $p$-harmonic function is smooth on the open set where $Du\ne0$. By \ref{C1}, its gradient is locally H\"older continuous and bounded away from zero on compact subsets of this set. Fix a point where $Du\ne0$ and choose a sufficiently small ball so that all gradient values lie in a convex ball disjoint from zero. For a coordinate direction $e_i$ and a small nonzero increment $h$, set $u_h(x)=(u(x+he_i)-u(x))/h$. Subtract the original equation from its translate to obtain
\begin{align*}
 \diver(A_h Du_h)&=0,\\
 A_h(x)&=\int_0^1 DA_p\bigl(Du(x)+s(Du(x+he_i)-Du(x))\bigr)\,ds,\\
 DA_p(\xi)&=|\xi|^{p-2}I_n+(p-2)|\xi|^{p-4}\xi\otimes\xi.
\end{align*}
In particular, for each vector $\zeta$ and each such gradient segment,
\[
 |\xi|^{p-2}|\zeta|^2\le \zeta^T DA_p(\xi)\zeta\le (p-1)|\xi|^{p-2}|\zeta|^2.
\]
The gradient segment stays a positive distance from zero. Moreover, \ref{C1} gives a uniform local H\"older bound for $A_h$. Since $\norm{u_h}_\infty\le\norm{Du}_\infty$, the interior divergence-form Schauder estimate \cite[Corollary~8.36]{gt} bounds the local $C^{1,\beta}$ norm of $u_h$ independently of $h$, after decreasing $\beta$ if necessary. Letting $h\to0$ gives $u_i\in C^{1,\beta}_{\rm loc}$ and $\diver(DA_p(Du)Du_i)=0$. Thus $u\in C^{2,\beta}_{\rm loc}$ on the noncritical set. The nondivergence-form coefficients are smooth functions of $Du$. Iterating the interior Schauder estimates \cite[Theorem~6.17]{gt} gives smoothness. Expanding the divergence yields
\begin{align*}
 \Delta_pu&=\sum_i\partial_i\bigl(|Du|^{p-2}u_i\bigr)\\
 &=|Du|^{p-2}\sum_i u_{ii}
   +(p-2)|Du|^{p-4}\sum_{i,k}u_k u_{ki}u_i.
\end{align*}
Dividing the equation by $(p-2)|Du|^{p-4}>0$ gives the nondivergence equation
\begin{equation}\label{2.2}
 Du^TD^2uDu+\frac{|Du|^2}{p-2}\Delta u=0.
\end{equation}
\item\label{C3} Let $u$ be a weak $W^{1,2}(B_r)$ solution of $\diver(ADu)=0$ in $B_r$, where $A$ is a constant symmetric positive definite matrix. For $0<\theta\le1/2$, the interior derivative estimates give
\begin{equation}\label{2.3}
 \int_{B_{\theta r}}|Du-{Du}_{B_{\theta r}}|^2\le C\theta^{n+2}\int_{B_r}|Du-{Du}_{B_r}|^2.
\end{equation}
Divide $A$ by its smallest eigenvalue. The linear change of variables $x=A^{1/2}y$ reduces the equation to the Laplace equation. For each $x\in B_{r/2}$, a ball centered at $A^{-1/2}x$ of radius $r/(2\sqrt{\lambda_{\max}(A)})$ is contained in the transformed domain. The harmonic mean-value and derivative estimates on these balls give the $L^2$-to-$L^\infty$ derivative bound used below \cite[Theorem~2.10]{gt}. The Jacobian and the factors in the transformed derivatives are controlled in terms of the ellipticity ratio. The constant $C$ depends only on $n$ and the ellipticity ratio of $A$.
Set $d={Du}_{B_r}$. Each component of $Du-d$ solves the same constant-coefficient equation. Translate the center to zero. The scaled interior derivative estimate and the minimizing property of the mean give
\begin{align*}
 \sup_{B_{r/2}}|D^2u|^2&\le Cr^{-n-2}\int_{B_r}|Du-d|^2,\\
 \int_{B_{\theta r}}|Du-{Du}_{B_{\theta r}}|^2
 &\le\int_{B_{\theta r}}|Du(x)-Du(0)|^2\\
 &\le |B_{\theta r}|(\theta r)^2\sup_{B_{r/2}}|D^2u|^2\\
 &\le C\theta^{n+2}\int_{B_r}|Du-d|^2.
\end{align*}

\end{enumerate}

\paragraph{Comparison.} Let $u$ and $v$ be a weak subsolution and supersolution, respectively, of the same inhomogeneous $p$-Laplace equation on a bounded Lipschitz domain $\Omega$. Suppose $w=(u-v)_+\in W^{1,p}_0(\Omega)$. Testing the difference with $w$ gives
\begin{align*}
 0&\ge\int_{\Omega}(A_p(Du)-A_p(Dv))\cdot Dw\\
 &=\int_{\{u>v\}}(A_p(Du)-A_p(Dv))\cdot(Du-Dv)\ge0.
\end{align*}
The flux $A_p$ is the gradient of the strictly convex function $|\xi|^p/p$ and is therefore strictly monotone. The integral inequalities force $Dw=0$ almost everywhere. The Poincar\'e inequality and the zero trace give $w=0$. This proves weak comparison, including the case of two weak solutions. For smooth strict barriers, we use classical second-derivative comparison at interior contacts. At each contact, the gradients agree. After any rescaling, we check that $Du$ is nonzero at the corresponding contact point, which allows us to apply \ref{C2} to $u$ near that point. All uses of second-derivative comparison below take place where the gradient is nonzero.

\begin{lemma}[Radial comparison]\label{thm:2.1}
Suppose $p-1>m$ and $u$ is $p$-harmonic in a neighborhood of $\overline B_J(x)$. Put $\gamma=1-m/(p-1)$. For $d=|y-x|\le J$,
\begin{equation}\label{2.4}
 u(y)-u(x)\le (d/J)^\gamma\sup_{\partial B_J(x)}(u-u(x)).
\end{equation}
The estimate also holds with $u$ replaced by $-u$.
\end{lemma}
\begin{proof}
Let $w(r)=r^\gamma$. Then $w'(r)=\gamma r^{\gamma-1}$ and $r^m|w'|^{p-2}w'=\gamma^{p-1}r^{m+(p-1)(\gamma-1)}=\gamma^{p-1}$. For a radial vector field $F(x)=F_r(r)(x-x_0)/r$, direct differentiation gives $\diver F=F_r'+mF_r/r=r^{-m}(r^mF_r)'$. Hence
\[
 \Delta_p w(r)=r^{-m}\frac{d}{dr}\left(r^m|w'(r)|^{p-2}w'(r)\right)=0\quad(r>0).
\]
Thus $w$ is $p$-harmonic away from its center, as is any constant multiple of $w$ plus a constant. Set $M=\sup_{\partial B_J(x)}(u-u(x))$ and compare $u$ with $u(x)+\varepsilon+M(d/J)^\gamma$. On the outer sphere, the comparison function exceeds $u$ by at least $\varepsilon$. By continuity, for sufficiently small $\rho>0$,
\[
 \sup_{|y-x|=\rho}|u(y)-u(x)|+|M|(\rho/J)^\gamma<\varepsilon,
\]
so the same boundary ordering holds on the inner sphere. Apply weak comparison on the annulus. Let $\rho\downarrow0$ and then $\varepsilon\downarrow0$ to obtain \eqref{2.4}. The argument does not require the radial profile to be a weak solution at the center.
\end{proof}

\section{Growth normalization and the exact anisotropic equation}
\begin{lemma}[Normalization]\label{thm:3.1}
Let $v$ be a nonaffine entire $p$-harmonic function satisfying \eqref{1.2}. There are $r>0$, an orthogonal matrix $O$ and a nonzero scalar $c$ such that 
\[u(x)=c(v(rOx)-v(0)),\] 
satisfies
\begin{equation}\label{3.1}
 u(0)=0,\quad u(e_n)=1,\quad \sup_{B_1}|u|=1,\quad |Du(0)|\le\tfrac12,
\end{equation}
\begin{equation}\label{3.2}
 \sup_{B_s}|u|\le(1+(p-1)^{-1})s^{1+B/(p-1)}\quad(s\ge1).
\end{equation}
\end{lemma}
\begin{proof}
For the original function $v$, set 
$$M(R)=\max_{\overline B_R}|v-v(0)|,$$ 
and 
$$\ell=1+\frac{B}{p-1}.$$ Suppose $M(R)/R$ were bounded for $R\ge1$. For every fixed ball $B_r$ and every $R>2r$, estimate \eqref{2.1} with $f=0$ would give
\[
 \osc_{B_r}Dv\le C_{n,p} \left(\frac{2r}{R}\right)^\beta \frac{M(R)}{R}\longrightarrow0.
\]
As $R\to\infty$, this implies that $Dv$ is constant on every ball $B_r$, contrary to the assumption that $v$ is nonaffine. Thus $M(R)/R$ is unbounded. Choose $R\ge1$ with 
\[\frac{M(R)}{R}\ge 2(1+(p-1)^{-1})(1+|Dv(0)|).\]
By \eqref{1.2}, there exists $C>0$ such that 
\[|v(x)|\le C(1+|x|^\ell)\quad ( x\in\R^n).\] 
For every $s\ge R\ge1$, we have
\[
 M(s)\le\max_{\overline B_s}|v|+|v(0)|
 \le C(1+s^\ell)+|v(0)|
 \le(2C+|v(0)|)s^\ell.
\]
Since $M(R)/R>0$ by the choice of $R$, it follows that
\[
 0<\frac{M(R)}{R^\ell}\le S:=\sup_{s\ge R}\frac{M(s)}{s^\ell}
 \le 2C+|v(0)|<\infty.
\]
Choose $r\ge R$ such that 
\[\frac{M(r)}{r^{\ell}}\ge \frac{S}{1+(p-1)^{-1}}.\] 
For $s\ge1$, the bound $M(rs)\le S(rs)^\ell$ gives
\[
 \frac{M(rs)}{M(r)}\le(1+(p-1)^{-1})s^\ell.
\]
Moreover, since $S\ge M(R)/R^\ell$ and $\ell>1$,
\begin{align*}
 \frac{M(r)}r&\ge\frac{S r^{\ell-1}}{1+(p-1)^{-1}}\\
 &\ge\frac{M(R)}{(1+(p-1)^{-1})R}(r/R)^{\ell-1}\\
 &\ge2(1+|Dv(0)|).
\end{align*}
Set $w=v-v(0)$ and $K_r=\max_{\partial B_r}|w|$, which is well defined by continuity and compactness. Since $w$ is $p$-harmonic and the constants $\pm K_r$ are also $p$-harmonic, the boundary inequalities
\[
 -K_r\le w\le K_r\qquad\text{on }\partial B_r
\]
and the weak comparison principle in Section~\ref{2} imply the same inequalities throughout $B_r$. By continuity,
\[
 M(r)=\max_{\overline B_r}|w|\le K_r
 =\max_{\partial B_r}|w|\le M(r).
\]
Thus $|v-v(0)|$ attains its maximum on $\partial B_r$. Choose an orthogonal matrix $O$ and a sign $\sigma\in\{-1,1\}$ so that 
\[u(x)=\frac{\sigma(v(rOx)-v(0))}{M(r)},\]
satisfies $u(e_n)=1$. To verify that $u$ is $p$-harmonic, take a test function $\psi$ in the new coordinates and use $\widetilde\psi(y)=\psi(O^Ty/r)$ in the original weak equation. We have
\begin{align*}
 Du(x)&=\frac{\sigma r}{M(r)}O^TDv(rOx),\\
 A_p(Du(x))&=\sigma (r/M(r))^{p-1} O^TA_p(Dv(rOx)),\\
 \int A_p(Du)\cdot D\psi\,dx
 &=\sigma(r/M(r))^{p-1} r^{1-n}\int A_p(Dv)\cdot D\widetilde\psi\,dy=0.
\end{align*}
The definition of $u$ gives 
\[\max_{\overline B_s}|u|=M(rs)/M(r).\] 
Also,
\[
 |Du(0)|=r|Dv(0)|/M(r)\le\frac{|Dv(0)|}{2(1+|Dv(0)|)}\le1/2.
\]
This verifies \eqref{3.1} and \eqref{3.2}.
\end{proof}

Let $u$ be $p$-harmonic in an open set $\Omega\subset\R^n$. For $1\le \Lambda\le p-1$, set $\eta=\Lambda/(p-1)$ and define 
\[S_\eta=\operatorname{diag}(\sqrt\eta I_m,1).\] 
For $z=(z',z_n)\in S_\eta^{-1}\Omega$, define
\begin{equation}\label{3.3}
 W^\Lambda(z',z_n)=\frac{u(\sqrt\eta z',z_n)-z_n}{\eta},\qquad V=W^1.
\end{equation}
Set 
\[P=DW^\Lambda(z)=(P_{x'},P_n),\quad a=1+\eta P_n.\]
At the point $x=S_\eta z$, the gradient of $u$ is $(\sqrt\eta P_{x'},a)$. At points where $Du(x)\ne0$, write 
\[X=D^2W^\Lambda(z)=\begin{pmatrix}X_{x'x'}& X_{x'x_n}\\ X_{x_nx'}& X_{x_nx_n}\end{pmatrix}.\]
Differentiating $u(S_\eta z)=z_n+\eta W^\Lambda(z)$ again gives
\[
 D^2u(S_\eta z)=\begin{pmatrix}X_{x'x'}&\sqrt\eta X_{x'x_n}\\\sqrt\eta X_{x_nx'}&\eta X_{x_nx_n}\end{pmatrix}.
\]
At $x=S_\eta z$, the three terms in \eqref{2.2} are
\begin{align*}
 |Du|^2&=a^2+\eta|P_{x'}|^2,\\
 \Delta u&=\eta X_{x_nx_n}+\tr X_{x'x'},\\
 Du^TD^2uDu&=\eta a^2 X_{x_nx_n}+2\eta a X_{x_nx'}P_{x'}
       +\eta P_{x'}^TX_{x'x'}P_{x'}\\
 &=\eta(P_{x'},a)^TX(P_{x'},a).
\end{align*}
Substituting these expressions into \eqref{2.2} and dividing by $\eta>0$ yields
\begin{equation}\label{3.4}
 \begin{aligned}
 \G_{p,\Lambda}(DW^{\Lambda},D^{2}W^{\Lambda})=\G_{p,\Lambda}(P,X)&=(P_{x'},a)^TX(P_{x'},a)\\
 &\quad+\frac{a^2+\eta|P_{x'}|^2}{p-2}
 (X_{x_nx_n}+\eta^{-1}\tr X_{x'x'})=0.
 \end{aligned}
\end{equation}
For a twice differentiable function $\phi$, set 
\[\G_{p,\Lambda}[\phi]=\G_{p,\Lambda}(D\phi,D^2\phi).\] For $\Lambda=1$, the equation at each such point takes the form $B_p(P)\cdot X=0$, where
\begin{equation}\label{3.5}
 \begin{aligned}
 B_p(P)&=(P_{x'},a)\otimes(P_{x'},a)+\frac{S}{p-2}\operatorname{diag}((p-1)I_m,1),\\
 a&=1+\frac{P_n}{p-1},\qquad S=a^2+\frac{|P_{x'}|^2}{p-1}.
 \end{aligned}
\end{equation}
Changing $\Lambda$ amounts to a further dilation in the first $m$ coordinates. Directly from \eqref{3.3} we have
\begin{equation}\label{3.6}
 W^\Lambda(z',z_n)=bW^{b\Lambda}(z'/\sqrt b,z_n)\quad(b>0)
\end{equation}
whenever both sides are defined. Indeed,
\[
 bW^{b\Lambda}(z'/\sqrt b,z_n)=\frac{b}{b\eta}\bigl(u(\sqrt{b\eta}\,z'/\sqrt b,z_n)-z_n\bigr)=W^\Lambda(z',z_n).
\]

\begin{lemma}[Local anisotropic radial comparison]\label{thm:3.2}
Suppose $p-1\ge2m$, $\Lambda\ge1$ and $0<\eta=\Lambda/(p-1)\le1$. Let 
\[\gamma=1-m/(p-1)\quad \text{and}\quad 0<R\le1/4.\] Assume the closed cylinder 
\[|z_n-z_{0,n}|\le R,\quad |z'-z_0'|\le R,\] 
is contained in $S_\eta^{-1}\Omega$ and that 
\[|W^\Lambda|\le M,\] 
there. Set 
\[L_0=1+\frac{2M}{R}+\frac{2M^{2}}{R^{2}}\] 
For $0<h\le R$, $|k|\le R$, and $d=(h^2+\eta|k|^2)^{1/2}$,
\begin{equation}\label{3.7}
 W^\Lambda(z_0'+k,z_{0,n}+h)-W^\Lambda(z_0',z_{0,n})
 \le\frac{|k|^2}{2h}+L_0d^\gamma+\frac m\Lambda d^\gamma|\log d|.
\end{equation}
For $k=0$ the right-hand side is $L_0h^\gamma+(m/\Lambda)h^\gamma|\log h|$.
\end{lemma}
\begin{proof}
Put $x_0=S_\eta z_0$. We establish an upper bound for $u(x)-u(x_0)$ by comparison with a radial profile. On the cylinder boundary, write 
\[x=(\sqrt\eta(z_0'+k),z_{0,n}+h),\]
with $h\in\R$ and $k\in\R^m$. There the increment of $u$ is at most $h+2M\eta$. On the end faces $|h|=R$, we have 
\[d-h+L_0\eta d\ge L_0\eta R\ge2M\eta.\] On the lateral face $|k|=R$, we have $d^2-h^2=\eta R^2>0$. Hence $d>|h|$ and $0<d+h\le 2d$, which give
\[
 d-h=\frac{d^2-h^2}{d+h}=\frac{\eta R^2}{d+h}\ge\frac{\eta R^2}{2d}.
\]
Using the arithmetic--geometric mean inequality and $L_0\ge 2M^2/R^2$, we obtain
\[
 d-h+L_0\eta d \ge\eta\left(\frac{R^2}{2d}+L_0d\right)\ge \eta R\sqrt{2L_0}\ge2M\eta.
\]
Since $d\le\sqrt2 R<1$ and $\gamma<1$, we have $d^\gamma\ge d$. Denote the open cylinder by
\[
 Q_R^\eta(x_0)=\{x=(x',x_n): |x'-\sqrt\eta z_0'|<\sqrt\eta R,\ |x_n-z_{0,n}|<R\}.
\]
For $x=(\sqrt\eta(z_0'+k),z_{0,n}+h)$, we have $d=|x-x_0|$. Define
\[
 \Phi(x)=u(x_0)+(1+L_0\eta)|x-x_0|^\gamma.
\]
The radial computation in Lemma~\ref{thm:2.1} shows that $\Phi$ is $p$-harmonic away from $x_0$. The boundary estimates give
\[
 u(x)-u(x_0)\le h+2M\eta\le(1+L_0\eta)d
 \le(1+L_0\eta)d^\gamma
 \qquad(x\in\partial Q_R^\eta(x_0)).
\]
Fix $\varepsilon>0$ and set $\Phi_\varepsilon=\Phi+\varepsilon$. Then $u\le\Phi_\varepsilon$ on the outer boundary. For $0<\rho<\sqrt\eta R$, define
\[
 \Omega_\rho=Q_R^\eta(x_0)\setminus\overline B_\rho(x_0).
\]
The domain is bounded and Lipschitz, with boundary $\partial Q_R^\eta(x_0)\cup\partial B_\rho(x_0)$. By continuity of $u$ at $x_0$, for sufficiently small $\rho>0$,
\[
 \sup_{\partial B_\rho(x_0)}|u-u(x_0)|<\varepsilon.
\]
Consequently, on the inner boundary,
\[
 u(x)<u(x_0)+\varepsilon
 \le u(x_0)+\varepsilon+(1+L_0\eta)\rho^\gamma
 =\Phi_\varepsilon(x).
\]
Removing the ball eliminates the radial singularity. Both $u$ and $\Phi_\varepsilon$ belong to $W^{1,p}(\Omega_\rho)$ and are weakly $p$-harmonic there. The boundary inequalities and the trace theorem give $(u-\Phi_\varepsilon)_+\in W^{1,p}_0(\Omega_\rho)$. Weak comparison in Section~\ref{2} gives $u\le\Phi_\varepsilon$ in $\Omega_\rho$. With $\varepsilon$ fixed, let $\rho\downarrow0$ to obtain the inequality on the punctured cylinder. Let $\varepsilon\downarrow0$ and extend the inequality to the center and the boundary by continuity. We obtain
\[
 u(x)-u(x_0)\le(1+L_0\eta)|x-x_0|^\gamma
 \qquad(x\in\overline{Q_R^\eta(x_0)}).
\]
Divide by $\eta$ and subtract $h/\eta$. The increment of $W^\Lambda$ is bounded above by
\[
 \frac{d-h}{\eta}+L_0d^\gamma+\frac{d^\gamma-d}{\eta}.
\]
Since $h>0$, we have
\[
 \frac{d-h}{\eta}=\frac{d^2-h^2}{\eta(d+h)}=\frac{|k|^2}{d+h}\le\frac{|k|^2}{2h}.
\] Since $0<d<1$ and $1-\gamma=m/(p-1)$, the last term satisfies
\[
 \frac{d^\gamma-d}{\eta}=\frac{d^\gamma}{\eta}\bigl(1-e^{-(m/(p-1))|\log d|}\bigr)
 \le\frac{m}{(p-1)\eta}d^\gamma|\log d|=\frac m\Lambda d^\gamma|\log d|.
\]
The last inequality follows from $1-e^{-s}\le s$ for $s\ge0$. Combining the three terms gives \eqref{3.7}.
\end{proof}

\section{Local amplitude control}\label{4}
\begin{theorem}[Local anisotropic amplitude estimate]\label{thm:4.1}
Let $n\geq 3$, $B>0$, and $p>2$.
Suppose that $u$ is an entire $p$-harmonic function
satisfying the growth condition \eqref{3.2} and the
normalization conditions
\[
u(0)=0,\qquad
u(e_n)=1,\qquad
\sup_{B_1}|u|=1.
\]
Then there exist an absolute constant $\delta>0$
and constants $M_0=M_0(n,B)>0$ and
$p_1=p_1(n,B)>2$ such that, whenever $p\geq p_1$,
the anisotropic correction $V$ defined in
\eqref{3.3} satisfies
\begin{equation}\label{4.1}
\|V\|_{L^\infty(B_\delta)}\leq M_0.
\end{equation}
\end{theorem}
\begin{proof}
Fix $n$ and $B$. Choose $\delta=10^{-3}$, so that $4\delta<1/2$ and $12\delta<1$. Suppose the assertion fails.

\medskip\noindent\textit{Step 1. The last amplitude crossing.}
For each positive integer $j$, choose $p_j\ge j+2m+2$ and a normalized solution $u_j$ for which
\[
 \norm{V_j}_{L^\infty(B_\delta)}>j.
\]
In particular, $p_j\to\infty$. Lemma~\ref{thm:2.1} gives
\[
 |u_j(x)|\le |x|^{\gamma_j}\quad (|x|\le1),\qquad
 \gamma_j=1-m/(p_j-1).
\]
Since $\gamma_j\to1$, for large $j$ we have 
\[\sup_{B_\delta}|u_j-x_n|\le\delta^{\gamma_j}+\delta<3\delta.\]
For $1\le \Lambda\le p_j-1$, define 
\[\mathcal M_j(\Lambda)=\sup_{B_\delta}|W_j^\Lambda|.\]
Joint continuity on $[1,p_j-1]\times\overline B_\delta$ implies continuity of $\mathcal M_j$. Since 
\[S_{\Lambda/(p_j-1)}B_\delta\subset B_\delta,\] 
we have
\[
 \mathcal M_j(\Lambda)\le 3\delta (p_j-1)/\Lambda.
\]
In particular $\mathcal M_j(p_j-1)<1$, whereas $\mathcal M_j(1)>1$. Define
\[
 \Lambda_j=\max\{\Lambda\in[1,p_j-1]:\mathcal M_j(\Lambda)=1\},\qquad \eta_j=\Lambda_j/(p_j-1),
 \qquad W_j=W_j^{\Lambda_j}.
\]
The intermediate value theorem and continuity ensure that the level set is nonempty and compact. If $\mathcal M_j(\Lambda)>1$ for some $\Lambda>\Lambda_j$, continuity between $\Lambda$ and $p_j-1$ would give another level-one crossing beyond $\Lambda_j$. We also have
\begin{align*}
 \mathcal M_j(1)&=\sup_{B_\delta} \Lambda_j|W_j(z'/\sqrt{\Lambda_j},z_n)|\le \Lambda_j,\\
 1&=\mathcal M_j(\Lambda_j)\le 3\delta (p_j-1)/\Lambda_j.
\end{align*}
The preceding inequalities and the last-crossing property give
\begin{equation}\label{4.2}
 \sup_{B_\delta}|W_j|=1,\quad \mathcal M_j(\Lambda)\le1\ (\Lambda_j\le \Lambda\le p_j-1),\quad
 \Lambda_j\ge\mathcal M_j(1)\to\infty,\quad 0<\eta_j\le3\delta.
\end{equation}
Since $4\eta_j\le12\delta<1$, the parameter $4\Lambda_j$ is admissible. By \eqref{3.6}, 
\[W_j(z',z_n)=4W_j^{4\Lambda_j}(z'/2,z_n).\]
The last-crossing property therefore yields
\begin{equation}\label{4.3}
 |W_j(z',z_n)|\le4\qquad (|z_n|\le\delta/3,\ |z'|\le5\delta/4).
\end{equation}
The map $(z',z_n)\mapsto(z'/2,z_n)$ sends the indicated region into $B_\delta$ because $(1/3)^2+(5/8)^2<1$.

\medskip\noindent\textit{Step 2. A distant radial comparison.}
Let $0<a_0<\delta/12$ and $J>4$. The choice of $a_0$ is made in Step~3. The radius $J$ will depend on $a_0$ but not on $j$. Let 
\[a_0\le z_{1,n}<z_{2,n}\le1, \quad|z_i'|\le\delta,\]
and set
\[
 x_i=(\sqrt{\eta_j}z_i',z_{i,n}),\quad h=z_{2,n}-z_{1,n},\quad
 d=(h^2+\eta_j|z_2'-z_1'|^2)^{1/2},\quad \vartheta=(d/J)^{\gamma_j}.
\]
Here $|x_1|<2$ and $d<2$. On $\partial B_J(x_1)$ we have $J-2\le |y|\le J+2$. Since $J>4$, the growth bound applies there with $s=|y|$ (by continuity on closed balls). Using $1+(p_j-1)^{-1}\le e^{1/(p_j-1)}$ gives
\[
 u_j(y)\le |y|+(J+2)\big(e^{c_J/(p_j-1)}-1\big),\qquad c_J=1+B\log(J+2).
\]
By Lemma~\ref{thm:2.1}, $u_j(x_2)\le (1-\vartheta)u_j(x_1)+\vartheta\sup_{\partial B_J(x_1)}u_j$. Using $|y|\le J+|x_1|$ on that sphere, subtracting the last coordinate and dividing by $\eta_j$ gives
\begin{align*}
 W_j(z_2',z_{2,n})\le {}&(1-\vartheta)W_j(z_1',z_{1,n})+\frac{d-h}{\eta_j}
 +\frac{J\vartheta-d}{\eta_j}\\
 &+\vartheta\frac{|x_1|-z_{1,n}}{\eta_j}
 +\frac{(J+2)\vartheta}{\eta_j}(e^{c_J/(p_j-1)}-1).
\end{align*}
The first geometric difference is at most $|z_2'-z_1'|^2/(2h)$. The other satisfies $(|x_1|-z_{1,n})/\eta_j\le |z_1'|^2/(2z_{1,n})$. To estimate the remaining terms uniformly as $d\downarrow0$, use
\[
 J\vartheta-d=J^{m/(p_j-1)}d^{\gamma_j}\big[1-(d/J)^{m/(p_j-1)}\big]
 \le (m/(p_j-1))J^{m/(p_j-1)}d^{\gamma_j}\log(J/d).
\]
For large $j$, we have $\gamma_j\ge1/2$, and $J^{m/(p_j-1)}$ is bounded. The function $d^{\gamma_j}\log(J/d)$ is uniformly bounded for $0<d\le2$ because $d^{1/2}|\log d|$ is bounded for $d\le1$. Since $(p_j-1)\eta_j=\Lambda_j$, dividing by $\eta_j$ bounds this term by $C(n,J)/\Lambda_j$. Also, $e^{c_J/(p_j-1)}-1\le C(B,J)/(p_j-1)$, so the last term is at most $C(B,J)/\Lambda_j$. We obtain
\begin{equation}\label{4.4}
 W_j(z_2',z_{2,n})\le (1-\vartheta)W_j(z_1',z_{1,n})+\frac{|z_2'-z_1'|^2}{2h}
 +\vartheta\frac{|z_1'|^2}{2z_{1,n}}+\frac{C(n,B,J)}{\Lambda_j}.
\end{equation}
For each fixed $J$, $\vartheta\le(2/J)^{1/2}$ for large $j$. In particular the sum of the last two errors is bounded by
\[
 (2/J)^{1/2}\frac{\delta^2}{2a_0}+\frac{C(n,B,J)}{\Lambda_j}.
\]
Once $a_0$ is fixed in Step~3, choose $J$ so that $(2/J)^{1/2}\le\min\{1/8,a_0\}$. Then take $j$ large enough that $C(n,B,J)/\Lambda_j\le\delta^2/2$. These choices give
\begin{equation}\label{4.5}
 0\le\vartheta\le1/8,\qquad
 \vartheta\frac{|z_1'|^2}{2z_{1,n}}+\frac{C(n,B,J)}{\Lambda_j}\le\delta^2.
\end{equation}
Apply the same argument to $-u_j(x',-x_n)$ to obtain \eqref{4.4} and \eqref{4.5} for $\widetilde W_j(z',z_n)=-W_j(z',-z_n)$. The reflected function satisfies the same absolute growth bound. The comparison does not require the normalization $u_j(e_n)=1$.

\medskip\noindent\textit{Step 3. Comparison across $z_n=0$.}
Every cylinder of radius $R=\delta/4$ centered at $|z_n|\le a_0$, $|z'|\le\delta$ lies in the band in \eqref{4.3}. Apply Lemma~\ref{thm:3.2} with $M=4$ and this $R$. For $0<h\le2a_0\le R$, comparison at fixed $z'$ gives
\[
 W_j(z',z_n+h)-W_j(z',z_n)\le L_0h^{\gamma_j}+(m/\Lambda_j)h^{\gamma_j}|\log h|,
 \qquad L_0=1+8/R+32/R^2.
\]
For large $j$, the right-hand side is bounded by $L_0 h^{1/2}+m h^{1/2}|\log h|$, which tends to zero as $h\downarrow0$. Choose $a_0>0$ sufficiently small in terms of $n,\delta$ to ensure
\begin{equation}\label{4.6}
 W_j(z',z_n+h)-W_j(z',z_n)\le\delta^2
 \quad(|z_n|\le a_0,\ |z'|\le\delta,\ 0<h\le2a_0).
\end{equation}
With this choice of $a_0$, fix $J$ and discard finitely many indices $j$ as in Step~2. The radius $J$ is thus independent of $j$.

\medskip\noindent\textit{Step 4. A lower bound across a fixed cylinder.}
Set $b=2\delta$, $b_+=4\delta$ and $T=3\delta/2$. For $a_0\le z_n\le b_+$ and $|z'|\le\delta$, apply \eqref{4.4} from $(z',z_n)$ to $(0,1)$. Since $W_j(0,1)=0$, this gives
\[
 (1-\vartheta)W_j(z',z_n)\ge-\frac{\delta^2}{2(1-b_+)}-\delta^2\ge-2\delta^2.
\]
Using $1-\vartheta\ge7/8$ gives $W_j(z',z_n)\ge-16\delta^2/7\ge-3\delta^2$. For $-a_0\le z_n<a_0$, set $h=a_0-z_n$ in \eqref{4.6} to obtain
\[
 W_j(z',z_n)\ge W_j(z',a_0)-\delta^2\ge-4\delta^2.
\]
The same inequality holds at $z_n=a_0$. For $-b\le z_n<-a_0$, apply \eqref{4.4} to $\widetilde W_j$ from $(z',a_0)$ to $(z',-z_n)$ with $z'$ fixed. This gives $\widetilde W_j(z',-z_n)\le4\delta^2+\delta^2$. By continuity, the bounds extend to the boundary and we have
\begin{equation}\label{4.7}
 W_j(z',z_n)\ge-\nu\quad(-b\le z_n\le b_+,\ |z'|\le\delta),\qquad \nu=6\delta^2.
\end{equation}

\medskip\noindent\textit{Step 5. A bound at $-Te_n$.}
Suppose $W_j(0,-T)>1/2$ along a subsequence. In reflected coordinates, compare $(0,T)$ with $(z',b)$ for $|z'|\le\delta$. Since $b-T=\delta/2$, we have
\[
 \widetilde W_j(z',b)\le-\tfrac12(1-\vartheta)+\frac{\delta^2}{2(b-T)}+\delta^2
 \le-\tfrac{7}{16}+\delta+\delta^2<-\tfrac14
\]
for our choice of $\delta$. Hence $W_j(z',-b)\ge1/4$ throughout the bottom disk. Set $D=b+b_+=6\delta$, $c=\delta^2/(4D)$, and define on $B_\delta\times(-b,b_+)$
\begin{equation}\label{4.8}
 \phi(z',z_n)=-\nu+c\left(\frac{b_+-z_n}{D}\right)^2-\frac c{\delta^2}|z'|^2.
\end{equation}
On the top and sides, $\phi\le-\nu\le W_j$. On the bottom, $\phi\le c<1/4\le W_j$. The derivatives are
\begin{align*}
 \phi_n&=-2c(b_+-z_n)/D^2, & \phi_{nn}&=2c/D^2,\\
 D_{z'}\phi&=-2cz'/\delta^2, & D_{z'}^2\phi&=-2cI_m/\delta^2,\\
 D_{z'}\phi_n&=0.
\end{align*}
Write $a=1+\eta_j\phi_n$ and $S=a^2+\eta_j|D_{z'}\phi|^2$. Since $2c/D=\delta^2/(2D^2)=1/72$ and $\eta_j\le3\delta$, we have $a^2\ge1/2$ and $a>0$ for small $\delta$. Also $|D_{z'}\phi|\le2c/\delta$. The identity $8c^2/\delta^4=1/(2D^2)$ gives $8c^3/\delta^4=c/(2D^2)$. Also, $a\le1$ and $|D_{z'}\phi|\le2c/\delta=1/12$, so $S\le1+3\delta/144$. Dropping the positive last-coordinate trace term gives
\[
 -\frac{2cmS}{(p_j-2)\eta_j\delta^2}
 =-\frac{2cmS}{\Lambda_j(1-(p_j-1)^{-1})\delta^2}\ge-\frac{C(n,\delta)}{\Lambda_j},
\]
where $p_j\ge3$ for large $j$. Substitution into \eqref{3.4} gives
\begin{align*}
 \G_{p_j,\Lambda_j}[\phi]
 &=\frac{2c}{D^2}a^2-\frac{2c}{\delta^2}|D_{z'}\phi|^2
 +\frac{S}{p_j-2}\left(\frac{2c}{D^2}-\frac{2cm}{\eta_j\delta^2}\right)\\
 &\ge\frac{c}{D^2}-\frac{8c^3}{\delta^4}-\frac{C(n,\delta)}{\Lambda_j}
 =\frac{c}{2D^2}-\frac{C(n,\delta)}{\Lambda_j}>0
\end{align*}
for large $j$. Suppose $W_j-\phi$ attains a negative interior minimum. If the contact occurs at $z_*$, then $\partial_n u_j(S_{\eta_j}z_*)=a>0$. Hence the equation holds classically near the contact. The gradients of $W_j$ and $\phi$ agree at $z_*$, while $D^2W_j(z_*)\ge D^2\phi(z_*)$. The matrix multiplying the Hessian in \eqref{3.4} is positive semidefinite. Consequently,
\[
 0=\G_{p_j,\Lambda_j}[W_j](z_*)\ge\G_{p_j,\Lambda_j}[\phi](z_*)>0.
\]
Thus the minimum cannot be negative, and $W_j\ge\phi$. At the origin,
\[
 0=W_j(0,0)\ge -6\delta^2+c(b_+/D)^2=-6\delta^2+\delta/54>0
\]
since $\delta<1/324$. This contradicts $W_j(0,0)=0$. Therefore $W_j(0,-T)\le1/2$ for all large $j$.

\medskip\noindent\textit{Step 6. Compression of the normalized amplitude.}
For $-\delta\le z_n\le-a_0$ and $|z'|\le\delta$, compare in reflected coordinates from $(z',-z_n)$ to $(0,T)$. Using $W_j(0,-T)\le1/2$, we obtain
\[
 W_j(z',z_n)\le\frac{1/2+\delta^2/[2(T-\delta)]+\delta^2}{1-\vartheta}
 \le\frac{1/2+\delta+\delta^2}{7/8}<\frac34.
\]
Starting at $(z',-a_0)$ in \eqref{4.6} gives $W_j(z',z_n)\le3/4+\delta^2$ for $|z_n|\le a_0$. For $a_0<z_n\le\delta$, compare $(z',a_0)$ with $(z',z_n)$ at fixed $z'$. Equations \eqref{4.4} and \eqref{4.5} give
\[
 W_j(z',z_n)\le(1-\vartheta)W_j(z',a_0)+\delta^2
 \le (1-\vartheta)(3/4+\delta^2)+\delta^2\le3/4+2\delta^2.
\]
This upper bound holds throughout $B_\delta$. Combining it with \eqref{4.7} gives $\sup_{B_\delta}|W_j|<1$, in contradiction with \eqref{4.2}. This proves \eqref{4.1}.
\end{proof}

\begin{corollary}[Rescaled amplitude]\label{thm:4.2}
Under the hypotheses of Theorem~\ref{thm:4.1}, let $\lambda=2/\delta$ and $\widehat u(x)=\lambda u(x/\lambda)$. Its anisotropic correction satisfies
\begin{equation}\label{4.9}
 \widehat V(z)=\lambda V(z/\lambda),\qquad D\widehat V(0)=DV(0),\qquad
 \norm{\widehat V}_{L^\infty(B_2)}\le\lambda M_0.
\end{equation}
\end{corollary}
\begin{proof}
The dilation preserves $p$-harmonicity and the gradient at the origin. By definition,
\begin{align*}
 \widehat V(z',z_n)&=(p-1)\bigl(\lambda u(z'/(\lambda\sqrt{p-1}),z_n/\lambda)-z_n\bigr)\\
 &=\lambda (p-1)\bigl(u(z'/(\lambda\sqrt{p-1}),z_n/\lambda)-z_n/\lambda\bigr)
 =\lambda V(z'/\lambda,z_n/\lambda).
\end{align*}
Differentiation gives $D\widehat V(z)=DV(z/\lambda)$. Since $B_2/\lambda=B_\delta$, estimate \eqref{4.1} gives \eqref{4.9}. The local results below do not require a growth normalization of $\widehat u$.
\end{proof}

\section{Intrinsic oscillation decay}\label{5}
In this section and the next, $u$ is $p$-harmonic in $S_{1/(p-1)}B_2$, and its correction $V$ satisfies
\begin{equation}\label{5.1}
 \norm{V}_{L^\infty(B_2)}\le M,\qquad M\ge n.
\end{equation}
We fix $n$ and $M$ and allow $p$ to increase. Unless stated otherwise, the constants in this section depend only on $n,M$.

\begin{lemma}[One-sided comparison modulus]\label{thm:5.1}
For $p-1\ge2m$, there is $C=C(n,M)$ such that if $z=(z',z_n)\in B_1$, $0<h\le1/4$ and $|k|\le1/4$, then
\begin{equation}\label{5.2}
 V(z'+k,z_n+h)-V(z',z_n)\le\frac{|k|^2}{2h}+C(h^2+(p-1)^{-1}|k|^2)^{1/8}.
\end{equation}
\end{lemma}
\begin{proof}
The cylinder of radius $R=1/4$ lies in $B_2$. Apply Lemma~\ref{thm:3.2} with $\Lambda=1$. Set $d=(h^2+(p-1)^{-1}|k|^2)^{1/2}$. Since $\gamma\ge1/2$, we have $d^\gamma\le d^{1/4}$ and
\[
 d^\gamma|\log d|\le d^{1/4}\sup_{s\ge0}s e^{-s/4}.
\]
Substitution into \eqref{3.7} gives \eqref{5.2}, with a constant depending only on $n,M$.
\end{proof}

For $r,H>0$ and $z_0=(z_0',z_{0,n})$ define the intrinsic cylinders
\begin{equation}\label{5.3}
 Q_{r,H}(z_0)=B_r(z_0')\times\left(z_{0,n}-\frac{r^2}{H},z_{0,n}+\frac{r^2}{H}\right),\qquad Q_r=Q_{r,1}.
\end{equation}
The half-length in the last coordinate is chosen so that an increment of size $r$ in the first $m$ coordinates and $r^2/H$ in the last coordinate gives a term of size $H$ in \eqref{5.2}.

\begin{lemma}[Intrinsic multiplicative decay]\label{thm:5.2}
There exist absolute constants $0<\theta,\kappa<1$ with $\theta^2<\kappa$, an absolute constant $\epsilon_0>0$ and a constant $C_0=C_0(n,M)$. Suppose $p-1\ge2m$, $z_0\in B_{1/2}$, $r,H>0$, $\osc_{Q_{r,H}(z_0)}V\le H$, and
\begin{equation}\label{5.4}
 r\le\min\{1/16,H\},\qquad \epsilon:=\frac{H^2}{(p-1)r^2}\le\epsilon_0,\qquad
 \delta_*:=\frac{nr^2}{H^2}\le\epsilon_0,\qquad r\le C_0^{-1}H^{5/2}.
\end{equation}
Then
\begin{equation}\label{5.5}
 \osc_{Q_{\theta r,\kappa H}(z_0)}V\le\kappa H.
\end{equation}
\end{lemma}
\begin{proof}
Normalize the amplitude by
\begin{equation}\label{5.6}
 W(y',y_n)=\frac{V(z_0'+ry',z_{0,n}+r^2y_n/H)-\inf_{Q_{r,H}(z_0)}V}{H}.
\end{equation}
Then $0\le W\le1$ on $Q_1=B_1\times(-1,1)$. Since $r\le H$ and $r\le1/16$, the points $(z_0'+ry',z_{0,n}+r^2y_n/H)$ lie in $B_1$. Write $P=DW$ and $X=D^2W$. The chain rule gives
\[
\begin{aligned}
 V_n&=H^2P_n/r^2, & D_{z'}V&=HP_{x'}/r,\\
 V_{nn}&=H^3X_{x_nx_n}/r^4, & D_{z'}V_n&=H^2X_{x'x_n}/r^3,\\
 D_{z'}^2V&=HX_{x'x'}/r^2.
\end{aligned}
\]
Evaluate the coefficients in \eqref{3.5} at $DV=(HP_{x'}/r,H^2P_n/r^2)$. Then $1+V_n/(p-1)=1+\epsilon P_n=a$ and $a^2+|D_{z'}V|^2/(p-1)=a^2+\epsilon|P_{x'}|^2=S$. The contractions are
\begin{align*}
 (D_{z'}V,a)^TD^2V(D_{z'}V,a)
 &=\frac{H^3}{r^4}\left(a^2X_{x_nx_n}+2aX_{x_nx'}P_{x'}+P_{x'}^TX_{x'x'}P_{x'}\right),\\
 V_{nn}+(p-1)\Delta_{z'}V&=\frac{H^3}{r^4}\left(X_{x_nx_n}+\frac{(p-1)r^2}{H^2}\tr X_{x'x'}\right).
\end{align*}
Substitute into \eqref{3.5} and divide by $H^3/r^4>0$ to obtain
\begin{equation}\label{5.7}
 \begin{aligned}
 \F_{p,r,H}(P,X)&=(P_{x'},a)^TX(P_{x'},a)+\frac{S}{p-2}\left(X_{x_nx_n}+\frac{(p-1)r^2}{H^2}\tr X_{x'x'}\right),\\
 a&=1+\epsilon P_n,\qquad S=a^2+\epsilon|P_{x'}|^2.
 \end{aligned}
\end{equation}
The equation holds classically at points corresponding to $Du\ne0$. For a twice differentiable function $\phi$, write $\F_{p,r,H}[\phi]=\F_{p,r,H}(D\phi,D^2\phi)$. In the following operator estimates we require $p\ge3$, which follows from $p-1\ge2m$ since $n\ge3$. Set $\A_0(P,X)=(P_{x'},1)^TX(P_{x'},1)$ and $\A_0[\phi]=\A_0(D\phi,D^2\phi)$. For each $K\ge1$, there is a constant $C=C(K)$ such that, whenever $|P|,\norm{X}_{\op}\le K$ and $\epsilon\le1$,
\begin{equation}\label{5.8}
 |\F_{p,r,H}(P,X)-\A_0(P,X)|\le C(\epsilon+\delta_*).
\end{equation}
Fix $K\ge1$ with $|P|,\norm X_{\op}\le K$. For $\epsilon\le1$, we have $|a-1|\le K\epsilon$, $|a|\le1+K$ and $S\le(1+K)^2+K^2=:S_K$. Expand the rank-one difference and use $|X_{x_nx'}|\le K$ to obtain
\begin{align*}
 &\big|(P_{x'},a)^TX(P_{x'},a)-(P_{x'},1)^TX(P_{x'},1)\big|\\
 &=\big|(a-1)((a+1)X_{x_nx_n}+2X_{x_nx'}P_{x'})\big|\\
 &\le K\epsilon\big((2+K)K+2K^2\big).
\end{align*}
For the trace part, since $|\tr X_{x'x'}|\le mK$ and $(p-1)/(p-2)\le2$ for $p\ge3$,
\begin{align*}
 \left|\frac S{p-2}\left(X_{x_nx_n}+\frac{(p-1)r^2}{H^2}\tr X_{x'x'}\right)\right|
 &\le 2S_KK\left((p-1)^{-1}+\frac{mr^2}{H^2}\right)\\
 &\le 2S_KK(\epsilon+\delta_*).
\end{align*}
The last inequality follows from $(p-1)^{-1}=\epsilon r^2/H^2\le\epsilon$ and $m\le n$. Combining the two estimates gives \eqref{5.8} with a constant depending only on $K$ (the factor $n$ is included in $\delta_*$).

Take $(y_i',y_{i,n})\in Q_1$ with $y_{2,n}>y_{1,n}$. Since $r\le H$ and $r\le1/16$, the increments in the arguments of $V$ are at most $2r^2/H\le1/8$ and $2r\le1/8$. Both arguments lie in $B_1$. We may therefore apply \eqref{5.2} and divide by $H$. The path cost becomes $|y_2'-y_1'|^2/[2(y_{2,n}-y_{1,n})]$, and the error becomes
\[
 \frac C H\left[\frac{r^4}{H^2}(y_{2,n}-y_{1,n})^2+\frac{r^2}{p-1}|y_2'-y_1'|^2\right]^{1/8}
 \le \frac{C'\sqrt r}{H^{5/4}}.
\]
Since $r^2/(p-1)=\epsilon r^4/H^2$ and $|y_{2,n}-y_{1,n}|,|y_2'-y_1'|\le2$, the bracket is at most $4(1+\epsilon)r^4/H^2$. Moreover, $r\le C_0^{-1}H^{5/2}$ implies
\[
 C'\sqrt r/H^{5/4}\le C' C_0^{-1/2}.
\]
Taking $C_0\ge(C'/\omega)^2$ gives
\begin{equation}\label{5.9}
 W(y_2',y_{2,n})-W(y_1',y_{1,n})\le\frac{|y_2'-y_1'|^2}{2(y_{2,n}-y_{1,n})}+\omega
\end{equation}
with a prescribed small absolute $\omega>0$.

Choose an absolute radius $r_0\in(0,1/2)$ and a constant $c>0$ satisfying $8c^2/r_0^4<1$ and $c<1/4$. Set $\kappa=1-c/8$. Choose $\theta>0$ and $\omega>0$ sufficiently small that $\theta^2/\kappa<1/8$ and
\begin{equation}\label{5.10}
 \kappa-\frac{(r_0+\theta)^2}{1-2\theta^2/\kappa}-\omega>\frac12,
 \qquad (1/2-\theta^2/\kappa)^2-\theta^2/r_0^2>\frac18.
\end{equation}
For example, $r_0=1/4$, $c=1/256$, $\kappa=1-c/8$, $\theta=1/32$ and $\omega=1/16$ satisfy both inequalities. The target cylinder in normalized coordinates is $\mathcal Q=\{ |y_n|<\theta^2/\kappa,\ |y'|<\theta\}$. If $\sup_{\mathcal Q}W\le\kappa$, the estimate follows from $W\ge0$. Otherwise choose $(y_*',y_{*,n})\in\mathcal Q$ with $W(y_*',y_{*,n})>\kappa$. Apply \eqref{5.9} from $(y',-1/2)$ to $(y_*',y_{*,n})$ to obtain
\[
 W(y',-1/2)>\kappa-\frac{(r_0+\theta)^2}{1-2\theta^2/\kappa}-\omega>\frac12\qquad (|y'|\le r_0).
\]
On $\mathcal D=B_{r_0}\times(-1/2,1/2)$ consider
\begin{equation}\label{5.11}
 \phi(y',y_n)=c(1/2-y_n)^2-\frac c{r_0^2}|y'|^2.
\end{equation}
The function $\phi$ is nonpositive on the top and sides and is at most $c$ on the bottom. Hence $\phi\le W$ on $\partial\mathcal D$. Its derivatives are $\phi_{nn}=2c$, $\phi_n=-2c(1/2-y_n)$, $D_{y'}\phi=-2cy'/r_0^2$, $D_{y'}^2\phi=-2cI_m/r_0^2$ and $D_{y'}\phi_n=0$. Therefore
\[
 \A_0[\phi]=2c-\frac{8c^3|y'|^2}{r_0^6}\ge2c-\frac{8c^3}{r_0^4}>c.
\]
We have $|\phi_n|\le2c$, $|D_{y'}\phi|\le2c/r_0$ and $\norm{D^2\phi}_{\op}\le2c\max\{1,r_0^{-2}\}$. These bounds depend only on $r_0,c$. Let $C_\phi$ denote the corresponding constant in \eqref{5.8}. Choose $0<\epsilon_0\le1$ so that $2C_\phi\epsilon_0<c/2$ and $2c\epsilon_0<1/2$. Then
\begin{align*}
 \F_{p,r,H}[\phi]&\ge\A_0[\phi]-C_\phi(\epsilon+\delta_*)>c/2,\\
 1+\epsilon\phi_n&\ge1-2c\epsilon_0>1/2.
\end{align*}
Suppose $W-\phi$ attains a negative interior minimum. At the contact $y_*$, we have $DW=D\phi$. At $x_*=S_{1/(p-1)}(z_0'+ry_*',z_{0,n}+r^2y_{*,n}/H)$, the derivative satisfies $\partial_n u(x_*)=1+\epsilon\phi_n(y_*)>1/2$. By \ref{C2}, $W$ is smooth near the contact. The coefficient matrix multiplying $X$ in \eqref{5.7} is positive semidefinite. Since $D^2W\ge D^2\phi$, we obtain $0=\F_{p,r,H}[W]\ge\F_{p,r,H}[\phi]>0$, a contradiction. Thus $W\ge\phi$. On $\mathcal Q$, inequality \eqref{5.10} gives $\phi>c/8=1-\kappa$. Since $W\le1$, its oscillation is at most $\kappa$. Rescaling gives \eqref{5.5}.
\end{proof}

\begin{lemma}[Finite-scale modulus]\label{thm:5.3}
There are $c_0=c_0(n,M)\in(0,1)$, $C_1=C_1(n,M)>0$, and an absolute exponent $\beta_0>0$ such that for every $0<s\le1$, if
\begin{equation}\label{5.12}
 p-1\ge C_1s^{-2\beta_0},\qquad \rho_s=c_0s^{\beta_0},
\end{equation}
then
\begin{equation}\label{5.13}
 \osc_{Q_{\rho_s}(z_0)}V\le s\qquad(z_0\in B_{1/2}).
\end{equation}
\end{lemma}
\begin{proof}
Use the constants $\theta,\kappa$ from Lemma~\ref{thm:5.2}. Set $H_0=2M$ and $r_0'=c_*s^3$, where $c_*=c_*(n,M)>0$ is small. Define $H_k=H_0\kappa^k$ and $r_k=r_0'\theta^k$. Let $k_*$ be the first index with $H_k\le s$. The radii in the first $m$ coordinates satisfy $r_{k+1}/r_k=\theta<1$, and the half-lengths in the last coordinate satisfy
\[
 \frac{r_{k+1}^2/H_{k+1}}{r_k^2/H_k}=\frac{\theta^2}{\kappa}<1.
\]
Thus the cylinders are nested. For $k<k_*$, we have $s<H_k\le2M$ and $r_k\le c_*s^3$. Since $s\le1$ and $H_k>s$,
\begin{align*}
 r_k&\le c_*s^3\le c_*s<c_*H_k,\\
 \frac{nr_k^2}{H_k^2}&\le nc_*^2s^4\le nc_*^2,\\
 \frac{r_k}{H_k^{5/2}}&\le c_*s^{1/2}\le c_*.
\end{align*}
Hence it suffices to choose $c_*\le\min\{1/16,\sqrt{\epsilon_0/n},C_0^{-1}\}$.

Write $\ell=|\log\kappa|$ and $b_0=|\log\theta|/\ell>0$. Since $k_*\le1+\ell^{-1}\log(H_0/s)$, we have
\[
 r_{k_*}\ge c_*\theta H_0^{-b_0}s^{3+b_0}=c_0s^{\beta_0},
 \qquad \beta_0=3+b_0,
\]
where we may decrease $c_0=c_*\theta H_0^{-b_0}$ to ensure $c_0<1$. Hence $H_k^2/((p-1)r_k^2)\le H_0^2/((p-1)c_0^2s^{2\beta_0})$. Choose $C_1$ large enough that $\epsilon\le\epsilon_0$ and $p-1\ge2m$. Since $z_0\in B_{1/2}$ and $r_0'\le1/16\le H_0$, the initial cylinder lies in $B_1$. Its oscillation is at most $H_0=2M$ by \eqref{5.1}. The parameter inequalities verified above and induction using Lemma~\ref{thm:5.2} now give $\osc_{Q_{r_{k_*},H_{k_*}}(z_0)}V\le H_{k_*}\le s$. Since $r_{k_*}\ge\rho_s$ and $H_{k_*}\le s\le1$, the final intrinsic cylinder contains $Q_{\rho_s}(z_0)$. This gives \eqref{5.13}.
\end{proof}
\begin{remark}
The modulus applies only on scales satisfying \eqref{5.12}. The subsequent argument respects this restriction and does not require a uniform modulus at arbitrarily small scales for fixed $p$.
\end{remark}

\section{Gradient stability in stretched coordinates}\label{6}
Assume \eqref{5.1}. We begin with a coarse gradient estimate. Its polynomial dependence on $p$ will be used to bound the logarithmic integral in the construction of the doubling penalty.
\begin{lemma}[A coarse gradient bound for $u$]\label{thm:6.1}
For $p>2$, a $p$-harmonic function in a neighborhood of $\overline B_r(x_0)$ satisfies
\begin{equation}\label{6.1}
 |Du(x_0)|\le\frac{C\sqrt{n+p-1}}{r}\inf_{c\in\R}\norm{u-c}_{L^\infty(B_r(x_0))}.
\end{equation}
Here $C$ is absolute. The same assertion holds for an open ball by taking smaller radii.
\end{lemma}
\begin{proof}
On the noncritical set put $g=|Du|$, $e=Du/g$, $H=D^2u$, and $a=I+(p-2)e\otimes e$. The normalized equation is $a\cdot H=0$. Its linearization on smooth functions is
\[
 \mathcal L w=a\cdot D^2w+b\cdot Dw,\qquad
 b=\frac{2(p-2)}{g}(I-e\otimes e)He.
\]
To compute $b$, differentiate $e=\xi/|\xi|$ in a direction $h$. This gives
\begin{align*}
 D_\xi e[h]&=h/g-\xi(\xi\cdot h)/g^3=(I-e\otimes e)h/g,\\
 D_\xi(a\cdot H)[h]&=2(p-2)(He)\cdot D_\xi e[h]\\
 &=\frac{2(p-2)}g\big((I-e\otimes e)He\big)\cdot h.
\end{align*}
Differentiating $a(Du)\cdot D^2u=0$ with respect to $x_i$ gives $a\cdot D^2u_i+b\cdot Du_i=0$. Moreover, $|b|\le2(p-1)\norm{H}_F/g$ and $b\cdot Du=0$. Hence $\mathcal Lu=0$. The product rule gives
\begin{equation}\label{6.2}
 \mathcal L(g^2)=2\sum_i(Du_i)^TaDu_i\ge2\norm{H}_F^2,
 \qquad \mathcal L(u-c)^2=2(Du)^TaDu=2(p-1)g^2.
\end{equation}
Set $\chi=1-|x-x_0|^2/r^2$. On the ball, $|D\chi|\le2/r$, $D^2\chi=-2I/r^2$ and $0\le\chi\le1$. The product rule yields
\begin{align*}
 \mathcal L(\chi^2g^2)
 &=\chi^2\mathcal L(g^2)+g^2\bigl(2\chi\mathcal L\chi+2D\chi^TaD\chi\bigr)
     +2(D\chi^2)^TaD(g^2)\\
 &\ge2\chi^2\norm{H}_F^2-\frac{4(n+p-1)}{r^2}g^2-12(p-1)\chi g\norm{H}_F|D\chi|.
\end{align*}
Here $\tr a=n+p-2$. The drift term is bounded below by $-4(p-1)\chi g\norm{H}_F|D\chi|$. Since $D(g^2)=2gHe$ and $\norm a_{\op}=p-1$, the cross term is bounded below by $-8(p-1)\chi g\norm{H}_F|D\chi|$. Apply Young's inequality in the form $12AB\le A^2+36B^2$, with $A=\chi\norm{H}_F$ and $B=(p-1)g|D\chi|$. We obtain
\begin{align*}
 \mathcal L(\chi^2g^2)&\ge \chi^2\norm{H}_F^2-4(n+p-1)r^{-2}g^2-36(p-1)^2g^2|D\chi|^2\\
 &\ge-4(n+p-1)r^{-2}g^2-144(p-1)^2r^{-2}g^2.
\end{align*}
In particular,
\[
 \mathcal L(\chi^2g^2)\ge-\frac{144(p-1)^2+4(n+p-1)}{r^2}g^2.
\]
Set $F=\chi^2g^2+C_2(n+p-1)(u-c)^2/r^2$ with $C_2=75$. The second identity in \eqref{6.2} gives
\[
 \mathcal LF\ge r^{-2}[2C_2(p-1)(n+p-1)-144(p-1)^2-4(n+p-1)]g^2>0
\]
where $g>0$. In fact, $p-1>1$ gives
\begin{align*}
 &150(p-1)(n+p-1)-144(p-1)^2-4(n+p-1)\\
 &\quad=6(p-1)^2-4(p-1)+n(150(p-1)-4)>0.
\end{align*}
Let $N_c=\norm{u-c}_{L^\infty(B_r(x_0))}$. On the boundary and on the critical set, $F\le C_2(n+p-1)N_c^2/r^2$. A maximum exceeding this level would lie in the noncritical interior, where smoothness gives $\mathcal LF\le0$. This contradicts the strict inequality above. Evaluate at $x_0$, where $\chi=1$, and take the infimum over $c$ to obtain \eqref{6.1}.
\end{proof}

\begin{corollary}[Coarse anisotropic derivative bound]\label{thm:6.2}
Under \eqref{5.1}, for all sufficiently large $p$ depending on $n,M$,
\begin{equation}\label{6.3}
 \norm{DV}_{L^\infty(B_1)}\le C(p-1)^{3/2}.
\end{equation}
\end{corollary}
\begin{proof}
For $z=(z',z_n)\in B_1$, consider the Euclidean ball of radius $r=(2\sqrt{p-1})^{-1}$ centered at $(z'/\sqrt{p-1},z_n)$. The map $S_{1/(p-1)}^{-1}$ has operator norm $\sqrt{p-1}$ and sends this ball into $B_{3/2}$. For a point $x=(x',x_n)$ in the ball, $|u(x',x_n)-z_n|\le|x_n-z_n|+M/(p-1)\le r+M/(p-1)$. Lemma~\ref{thm:6.1} gives
\[
 |Du(z'/\sqrt{p-1},z_n)|\le C\sqrt{n+p-1}(1+2M/\sqrt{p-1})\le C\sqrt{p-1}.
\]
Since $V_n=(p-1)(u_n-1)$ and $D_{z'}V=\sqrt{p-1}\,D_{x'}u$, we obtain $|DV|\le (p-1)(|Du|+1)\le C(p-1)^{3/2}$.
\end{proof}

\subsection{A factorization uniform on a growing gradient range}
Let $L=(p-1)^{1/4}$. Set $J_L=\operatorname{diag}(I_m,L^{-1})$. For $\xi=(\xi',\xi_n)$ with $J_L\xi\in B_2$, define
\begin{equation}\label{6.4}
 U(\xi',\xi_n)=V(\xi',\xi_n/L)=V(J_L\xi).
\end{equation}
For $P=DU(\xi)=(v,P_n)$, the gradient of $u$ at $x=S_{1/(p-1)}J_L\xi$ is $(v/\sqrt{p-1},a)$, where $a=1+LP_n/(p-1)$. Substitute $\partial_n V=LU_n$, $D_{z'}V=D_{\xi'}U$, $V_{nn}=L^2U_{nn}$ and $D_{z'}V_n=LD_{\xi'}U_n$ into \eqref{3.5} to obtain
\begin{equation}\label{6.5}
 \widehat B(P)\cdot D^2U=0,\quad
 \widehat B(P)=\begin{pmatrix}v\otimes v+d I_m&La v\\La v^T&L^2(a^2+c)\end{pmatrix},
\end{equation}
where $S=a^2+|v|^2/(p-1)$, $c=S/(p-2)$, $d=(p-1)S/(p-2)$. This equation holds classically whenever the gradient of $u$ at the corresponding point is nonzero.

\begin{lemma}[Uniform factorization]\label{thm:6.3}
There are an absolute $\lambda_0>0$ and a constant $C_*=C_*(n)$ such that, for all sufficiently large $p$ and all $|P|\le2L$, where $L=(p-1)^{1/4}$, the matrix in \eqref{6.5} admits a smooth factorization
\begin{equation}\label{6.6}
 \widehat B(P)=\lambda_0I_n+C(P)C(P)^T.
\end{equation}
On this gradient ball,
\begin{equation}\label{6.7}
 \norm{C(P)-C(Q)}_F\le C_*|P-Q|,\qquad \tr\widehat B(P)\le C_*L^2.
\end{equation}
The corresponding derivative $\partial_n u=a$ is bounded away from zero.
\end{lemma}
\begin{proof}
On $|P|\le2L$, both $|P_n|$ and $|v|$ are at most $2L$. Since $L^2/(p-1)=(p-1)^{-1/2}$, we have
\begin{align*}
 |a-1|&\le 2L^2/(p-1),\\
 |S-1|&\le |a-1|(|a|+1)+|v|^2/(p-1)\le C L^2/(p-1),\\
 0<c&=S/(p-2)\le C/(p-1),\\
 |d-1|&=\left|S-1+\frac{S}{p-2}\right|\le C(L^2/(p-1)+(p-1)^{-1}).
\end{align*}
In particular, $a\to1$ and $d\to1$ uniformly on the growing gradient ball. Choose $\lambda_0=1/64$. Define
\begin{align*}
 b&=a^2+c-\lambda_0/L^2, &\alpha&=L\sqrt b, &w&=av/\sqrt b,\\
 k&=(c-\lambda_0/L^2)/b, & E&=(d-\lambda_0)I_m+kv\otimes v.
\end{align*}
For large $p$, $b$ is bounded above and bounded away from zero. Direct block multiplication gives
\begin{align*}
 \alpha^2&=L^2(a^2+c)-\lambda_0,\qquad \alpha w=Lav,\\
 w\otimes w+E&=(d-\lambda_0)I_m+\left(\frac{a^2}{b}+\frac{c-\lambda_0/L^2}{b}\right)v\otimes v\\
 &=(d-\lambda_0)I_m+v\otimes v.
\end{align*}
Consequently,
\[
 \widehat B(P)-\lambda_0 I_n=\begin{pmatrix}w\otimes w+E&\alpha w\\\alpha w^T&\alpha^2\end{pmatrix}.
\]
For large $p$, we have $b\ge1/2$. Hence $k\ge-2\lambda_0/L^2$ and $k_+\le 2c\le C/(p-1)$. For $\zeta\in\R^m$, these inequalities give
\begin{align*}
 \zeta^TE\zeta&=(d-\lambda_0)|\zeta|^2+k(v\cdot\zeta)^2\\
 &\ge (d-\lambda_0-2\lambda_0|v|^2/L^2)|\zeta|^2\ge(d-9\lambda_0)|\zeta|^2,\\
 \zeta^TE\zeta&\le(d+ C|v|^2/(p-1))|\zeta|^2\le(d+4CL^2/(p-1))|\zeta|^2.
\end{align*}
Since $d\to1$ and $L^2/(p-1)\to0$ uniformly, for large $p$ we have $d\ge3/4$ and $d+4CL^2/(p-1)\le2$. Our choice of $\lambda_0$ gives $d-9\lambda_0\ge39/64>1/2$. Thus $c_2 I_m\le E\le C_2I_m$ with $c_2=1/2$ and $C_2=2$. Hence
\begin{equation}\label{6.8}
 C(P)=\begin{pmatrix}E^{1/2}&w\\0&\alpha\end{pmatrix}
\end{equation}
has the desired factorization.

We next bound the Lipschitz constant independently of $L$. In the following calculation, a prime denotes differentiation along an arbitrary unit direction in the space of $P$. Differentiating the definitions gives
\begin{align*}
 |a'|&\le L/(p-1), & |S'|&\le2|a|L/(p-1)+2|v|/(p-1)=O(L/(p-1)),\\
 |c'|&=O(L/(p-1)^2), & |d'|&=O(L/(p-1)),\qquad |b'|=O(L/(p-1)).
\end{align*}
Using $b\ge c_2'>0$, we obtain
\begin{align*}
 |\alpha'|&=\frac{L|b'|}{2\sqrt b}=O(L^2/(p-1)),\\
 |(a/\sqrt b)'|&\le |a'|/\sqrt b+|a||b'|/(2b^{3/2})=O(L/(p-1)),\\
 |w'|&=O(1+L^2/(p-1)).
\end{align*}
Since $p-1=L^4$, we have $|k|=O((p-1)^{-1}+L^{-2})=O(L^{-2})$. The quotient rule gives
\[
 |k'|\le \frac{|c'|+|k||b'|}{b}=O(L/(p-1)^2+1/(L(p-1)))=O(1/(L(p-1))).
\]
Consequently
\[
 \norm{E'}_F\le \sqrt m|d'|+|k'||v|^2+2|k||v|
 =O_n(L/(p-1)+L^{-1}).
\]
Write $R=E^{1/2}$. The map $H\mapsto RH+HR$ is invertible on symmetric matrices because $R$ is positive definite. The implicit function theorem thus gives differentiability of $R$. Differentiating $R^2=E$ gives $RR'+R'R=E'$. Take the Frobenius inner product with the symmetric matrix $R'$ and use cyclicity of the trace to obtain
\begin{align*}
 R'\cdot E'&=\tr(R'RR')+\tr(R'R'R)=2\tr(R(R')^2)\\
 &\ge 2\sqrt{c_2}\tr((R')^2)=2\sqrt{c_2}\norm{R'}_F^2.
\end{align*}
By Cauchy--Schwarz, $|R'\cdot E'|\le\norm{R'}_F\norm{E'}_F$. If $R'\ne0$, division gives $\norm{R'}_F\le(2\sqrt{c_2})^{-1}\norm{E'}_F$. The same inequality holds when $R'=0$. Thus the unit directional derivatives of the factor in \eqref{6.8} are bounded by a dimension-dependent constant on $|P|\le2L$. Integrate along the segment from $P$ to $Q$ to obtain the Lipschitz bound. Finally,
\[
 \tr\widehat B=L^2(a^2+c)+|v|^2+md=O_n(L^2).
\]
Since $a\to1$ uniformly, the derivative $\partial_n u=a$ is bounded away from zero.
\end{proof}

\subsection{Doubling variables at noncritical contacts}
\begin{lemma}[Large-slope exclusion]\label{thm:6.4}
Under \eqref{5.1}, for all sufficiently large $p$ depending on $n,M$ the function $U$ of \eqref{6.4} satisfies $|DU(0)|\le L$, where $L=(p-1)^{1/4}$.
\end{lemma}
\begin{proof}
Set $K=16M$ and let $C_*$ be the constant from Lemma~\ref{thm:6.3}. Choose $s=s_p=\sigma/(1+\log(p-1))$, with $\sigma>0$ sufficiently small in terms of $n,M$. Set $\rho=\rho_s=c_0s^{\beta_0}$ as in Lemma~\ref{thm:5.3}. For all sufficiently large $p$,
\begin{equation}\label{6.9}
 p-1\ge C_1s^{-2\beta_0},\qquad L\ge 8M\rho^{-2},\qquad L\ge64M,
\end{equation}
because the right-hand sides of the first two inequalities grow only as fixed powers of $1+\log(p-1)$. Increase $p$ further to satisfy Corollary~\ref{thm:6.2} and Lemma~\ref{thm:6.3}. Lemma~\ref{thm:5.3} gives $\osc_{Q_\rho(z_0)}V\le s$ for $z_0\in B_{1/2}$. The chain rule and Corollary~\ref{thm:6.2} give $|DU(\xi)|\le |DV(J_L\xi)|\le G_p=C(p-1)^{3/2}$ whenever $J_L\xi\in B_1$.

Choose a continuous cutoff $\chi:[0,\infty)\to[0,1]$ equal to one on $[0,2s/L]$ and zero on $[4s/L,\infty)$. Define
\begin{align}\label{6.10}
 h(\xi)=\chi(\xi)\left[\frac{2KC_*^2L}{\lambda_0}\min\{s/\xi,G_p\}+\frac{KC_*L^2}{\lambda_0}\right],
\end{align}
where the minimum at zero means $G_p$. Set
\begin{equation}\label{6.11}
 \varphi(r)=Lr-\int_0^r(r-\xi)h(\xi)\,d\xi.
\end{equation}
Continuity of $h$, including at zero, gives $\varphi\in C^2([0,\infty))$ with right derivatives at zero. Differentiation gives
\[
 \varphi'(r)=L-\int_0^r h(\xi)\,d\xi,\qquad \varphi''(r)=-h(r),\qquad \varphi'(0)=L.
\]
If $s/G_p\ge 4s/L$, the integral of the minimum is at most $G_p(4s/L)\le s$. Otherwise the integral equals
\[
 \int_0^{s/G_p}G_p\,d\xi+\int_{s/G_p}^{4s/L}\frac{s}{\xi}\,d\xi
 =s+s\log(4G_p/L).
\]
In both cases we obtain
\[
 \int_0^{4s/L}\min\{s/\xi,G_p\}\,d\xi\le s[1+\log_+(4G_p/L)].
\]
It follows that
\[
 \frac1L\int_0^\infty h(\xi)\,d\xi\le
 \frac{2KC_*^2}{\lambda_0}s[1+\log_+(4G_p/L)] +\frac{4KC_*}{\lambda_0}s
 \le C(n,M)\sigma.
\]
Since $G_p/L=C(p-1)^{5/4}$, the polynomial gradient bound suffices. Fix $0<\sigma\le1$ so that $C(n,M)\sigma\le1/2$. Increase the lower threshold for $p$ to ensure \eqref{6.9} for this fixed $\sigma$. The derivative identities yield
\begin{equation}\label{6.12}
 L/2\le\varphi'(r)\le L,\qquad \varphi(r)\ge Lr/2.
\end{equation}
Set $D_L=J_L^TJ_L=\operatorname{diag}(I_m,L^{-2})$ and define the stretched ellipsoid $\mathcal E_L=\{x:x^TD_Lx<1/4\}$. On $\overline{\mathcal E}_L\times\overline{\mathcal E}_L$, consider
\begin{equation}\label{6.13}
 \Phi(x,y)=U(x)-U(y)-\varphi(|x-y|)-Kx^TD_Lx.
\end{equation}
Suppose $\Phi$ attains a positive maximum at $(x,y)$. Set $D=U(x)-U(y)>0$. Since $D\le2M$, we have $x^TD_Lx<2M/K=1/8$, so $x$ is interior. If $y$ were on the boundary, then $|x-y|\ge |D_L^{1/2}(x-y)|>1/2-1/\sqrt8>1/8$. This would give $\varphi(|x-y|)>L/16\ge4M$, contrary to the positive maximum. Thus both points are interior. On the diagonal $\Phi(x,x)=-Kx^TD_Lx\le0$, so $x\ne y$. Set $r=|x-y|$ and $e=(x-y)/r$. Positivity of the maximum and \eqref{6.12} give $Lr/2\le\varphi(r)<D\le2M$. Thus
\[
 r<4M/L\le\rho^2/2.
\]
Since $|J_L x|^2=x^TD_Lx<1/4$, we have $J_Lx\in B_{1/2}$. The separation in the last coordinate is at most $r/L\le r<\rho^2$, and the separation in the first $m$ coordinates is less than $\rho$ because $\rho<1$. Thus $J_Lx$ and $J_Ly$ both lie in $Q_\rho(J_Lx)$. The modulus gives $D\le s$. The ellipsoid is convex, so the coarse gradient bound applies along the segment between $x$ and $y$. Hence
\begin{equation}\label{6.14}
 D\le\min\{s,G_pr\},\qquad r<2s/L.
\end{equation}
In particular $\chi(r)=1$.

By \ref{C1}, $U$ is differentiable at both interior points. The first derivative conditions for $\Phi$ give
\[
 P_x=DU(x)=\varphi'(r)e+2KD_Lx,\qquad P_y=DU(y)=\varphi'(r)e.
\]
Since $|D_Lx|\le |D_L^{1/2}x|<1/2$, $K\le L/4$ and $\varphi'\le L$, we have $|P_x|,|P_y|\le2L$. Moreover,
\begin{equation}\label{6.15}
 |P_x-P_y|^2=4K^2|D_Lx|^2\le4K^2x^TD_Lx\le4KD.
\end{equation}
At the two points $S_{1/(p-1)}J_Lx$ and $S_{1/(p-1)}J_Ly$, we have $\partial_n u=a\ge1-2L^2/(p-1)>0$ for large $p$. By \ref{C2}, $U$ is smooth near each contact. We may therefore apply the classical second derivative test to \eqref{6.13}. Set $X=D^2U(x)$, $Y=D^2U(y)$ and
\[
 Z=D^2[\varphi(|\cdot|)](x-y)=\varphi''(r)e\otimes e+\frac{\varphi'(r)}r(I-e\otimes e).
\]
For a displacement $(\xi,\zeta)\in\R^n\times\R^n$, the second derivative of the radial penalty is $(\xi-\zeta)^TZ(\xi-\zeta)$. The localization term contributes $2K\xi^TD_L\xi$. At the maximum, $D^2\Phi\le0$ gives
\[
 \xi^TX\xi-\zeta^TY\zeta\le(\xi-\zeta)^TZ(\xi-\zeta)+2K\xi^TD_L\xi.
\]
Since this holds for every pair $(\xi,\zeta)$, we have the matrix inequality
\begin{equation}\label{6.16}
 \begin{pmatrix}X&0\\0&-Y\end{pmatrix}
 \le\begin{pmatrix}Z&-Z\\-Z&Z\end{pmatrix}
 +\begin{pmatrix}2KD_L&0\\0&0\end{pmatrix}.
\end{equation}
We use the factorization only on the tested gradient range. Let $R_e=I-2e\otimes e$ be the orthogonal reflection. Form the positive semidefinite $2n\times2n$ matrix
\[
 \mathcal P=\begin{pmatrix}\sqrt{\lambda_0}I_n\\\sqrt{\lambda_0}R_e\end{pmatrix}
             \begin{pmatrix}\sqrt{\lambda_0}I_n\\\sqrt{\lambda_0}R_e\end{pmatrix}^{\!T}
 +\begin{pmatrix}C(P_x)\\ C(P_y)\end{pmatrix}
             \begin{pmatrix}C(P_x)\\ C(P_y)\end{pmatrix}^{\!T}.
\]
Since $R_e^2=I_n$, the diagonal blocks are $\lambda_0I_n+C(P_x)C(P_x)^T=\widehat B(P_x)$ and $\lambda_0R_eR_e^T+C(P_y)C(P_y)^T=\widehat B(P_y)$. If $S\le T$ are symmetric and $\mathcal P\ge0$, then $\mathcal P\cdot(T-S)\ge0$ by diagonalization of $\mathcal P$. Contracting \eqref{6.16} with this matrix preserves the inequality. The left-hand side is
\[
 \widehat B(P_x)\cdot X-\widehat B(P_y)\cdot Y=0
\]
by \eqref{6.5} at $x$ and $y$. For any two $n\times n$ matrices $F_1,F_2$, the block contribution to the right-hand side is
\begin{align*}
 &\tr\left(\begin{pmatrix}F_1\\F_2\end{pmatrix}^{\!T}
      \begin{pmatrix}Z&-Z\\-Z&Z\end{pmatrix}
      \begin{pmatrix}F_1\\F_2\end{pmatrix}\right)\\
 &\qquad=\tr(F_1^TZF_1-F_1^TZF_2-F_2^TZF_1+F_2^TZF_2)\\
 &\qquad=\tr((F_1-F_2)^TZ(F_1-F_2)).
\end{align*}
In the reflection part, $F_1-F_2=\sqrt{\lambda_0}(I-R_e)=2\sqrt{\lambda_0}e\otimes e$. Since $Ze=\varphi''(r)e$, the trace equals
\[
 4\lambda_0\tr((e\otimes e)Z(e\otimes e))=4\lambda_0\varphi''(r).
\]
In the synchronous part, set $F=C(P_x)-C(P_y)$. Since $Z\le (\varphi'(r)/r)I_n$, summing over the columns $F_i$ gives
\[
 \tr(F^TZF)=\sum_i F_i^TZF_i\le\frac{\varphi'(r)}r\sum_i|F_i|^2
 =\frac{\varphi'(r)}r\norm{F}_F^2.
\]
The localization term contributes $2K\widehat B(P_x)\cdot D_L$. Since $0<D_L\le I$ and $\widehat B(P_x)\ge0$, Lemma~\ref{thm:6.3} gives
\[
 \widehat B(P_x)\cdot D_L\le\tr\widehat B(P_x)\le C_*L^2.
\]
Together with the two trace calculations, this yields
\begin{align*}
 0&\le4\lambda_0\varphi''(r)+\frac{\varphi'(r)}r\norm{C(P_x)-C(P_y)}_F^2
      +2K\widehat B(P_x)\cdot D_L\\
 &\le4\lambda_0\varphi''(r)+4KC_*^2 L\min\{s/r,G_p\}+2KC_*L^2,
\end{align*}
where the last inequality follows from \eqref{6.14} and \eqref{6.15}. Since $\chi(r)=1$, substitute \eqref{6.10} into $\varphi''=-h$ to obtain the upper bound
\[
 -4KC_*^2L\min\{s/r,G_p\}-2KC_*L^2<0.
\]
This contradiction gives $\Phi\le0$. Set $x=0$ and let $y$ tend to zero in the direction opposite to $DU(0)$, or in any direction if the gradient vanishes. Since $U$ is differentiable and $\varphi'(0)=L$, the inequality $U(0)-U(y)\le\varphi(|y|)$ gives $|DU(0)|\le L$.
\end{proof}

\begin{proposition}[Local gradient stability]\label{thm:6.5}
Under \eqref{5.1}, there exists $p_2=p_2(n,M)$ such that, for $p\ge p_2$,
\begin{equation}\label{6.17}
 |V_n(0)|\le (p-1)^{1/2},\qquad |D_{z'}V(0)|\le (p-1)^{1/4},\qquad u_n(0)\ge1-(p-1)^{-1/2}.
\end{equation}
\end{proposition}
\begin{proof}
Lemma~\ref{thm:6.4} gives $|DU(0)|\le L$. Since $V_n=LU_n$, $D_{z'}V=D_{\xi'}U$ and $L=(p-1)^{1/4}$, this implies the first two bounds. The identity $u_n(0)=1+V_n(0)/(p-1)$ gives the last bound.
\end{proof}

\section{Proof of the growth-rigidity theorem}\label{7}
Fix $n\ge3$ and $B>0$. Take $M_0$ and $p_1$ from Theorem~\ref{thm:4.1}. Set $\lambda=2/\delta$ and $M=\max\{n,\lambda M_0\}$. With $p_2$ from Proposition~\ref{thm:6.5}, define
\[
 p_0(n,B)=\max\{p_1(n,B),p_2(n,M),6\}.
\]
All thresholds in the preceding estimates depend only on $n$ and $B$, since $M$ does. Fix $p\ge p_0(n,B)$. Suppose that an entire $p$-harmonic function satisfying \eqref{1.2} is nonaffine. Lemma~\ref{thm:3.1} gives a normalized solution $u$ with $|Du(0)|\le1/2$. By Corollary~\ref{thm:4.2}, $\widehat u(x)=\lambda u(x/\lambda)$ has a correction $\widehat V$ satisfying $\norm{\widehat V}_{L^\infty(B_2)}\le M$. Proposition~\ref{thm:6.5} applies to $\widehat u$. As $D\widehat u(0)=Du(0)$, we obtain
\[
 \frac12\ge |Du(0)|\ge u_n(0)
 =\widehat u_n(0)\ge1-(p-1)^{-1/2}>\frac12.
\]
This contradiction proves Theorem~\ref{thm:1.1}.

\section{From Liouville rigidity to the inhomogeneous endpoint}\label{8}
We now keep $p$ fixed. A failure of the endpoint estimate yields a sequence of rescaled solutions with a nonconstant limiting gradient. The limiting equation depends on whether the normalized affine gradients remain bounded.

\begin{proposition}[Endpoint transfer]\label{thm:8.1}
Fix the dimension $n$ and let $p>2$ and $\alpha=1/(p-1)$. Suppose every entire $p$-harmonic $h$ in $\R^n$ satisfying $|h(x)|\le C_h(1+|x|^{1+\alpha})$ for some finite $C_h$ is affine. Then \eqref{1.3} holds for this $n$ and $p$.
\end{proposition}
\begin{proof}
Suppose \eqref{1.3} fails. Set $N=\norm{u}_{L^\infty(B_1)}+\norm f_{L^\infty(B_1)}^{1/(p-1)}$. If $0<N<\infty$, replace $u$ by $u/N$ and $f$ by $f/N^{p-1}$. The case $N=0$ is trivial. The normalization bounds the values, and \eqref{2.1} bounds the interior gradients. Thus failure of \eqref{1.3} yields a sequence satisfying
\begin{equation}\label{8.1}
 -\Delta_p u_j=f_j\text{ in }B_1,\quad
 \norm{u_j}_{L^\infty(B_1)}+\norm{f_j}_{L^\infty(B_1)}^{1/(p-1)}\le1,
 \quad [Du_j]_{C^\alpha(B_{1/2})}\to\infty.
\end{equation}
No finiteness assumption on the endpoint seminorms is needed. Each $Du_j$ is continuous by \ref{C1}, so the seminorm is a supremum of finite difference quotients, from which a divergent sequence can be chosen. Applying \eqref{2.1} on fixed interior balls gives uniform $C^{1,\beta}$ bounds on $\overline B_{3/4}$ for some fixed $\beta>0$. In particular, $|Du_j|\le C_0$ there, independently of $j$.

Choose $x_j,y_j\in B_{1/2}$ with $s_j=|x_j-y_j|>0$ and
\[
 |Du_j(x_j)-Du_j(y_j)|/s_j^\alpha\to\infty.
\]
Because $|Du_j|\le C_0$ there, $s_j\to0$. Fix $\rho_0=1/8$ and discard finitely many indices so that $s_j\le\rho_0$. Define
\[
 E_j(r)=\max_{\overline B_r(x_j)}|Du_j-Du_j(x_j)|\quad(0\le r\le\rho_0).
\]
The parametrization $x_j+r\overline B_1$ and continuity of $Du_j$ imply continuity of $E_j(r)$. Choose $r_j\in[s_j,\rho_0]$ maximizing $E_j(r)/r^\alpha$ on that interval, and set
\[
 M_j=E_j(r_j)/r_j^\alpha,\qquad \mu_j=E_j(r_j)=M_jr_j^\alpha.
\]
We have $M_j\to\infty$ and $0<\mu_j\le2C_0$. The identity $r_j^\alpha=\mu_j/M_j\le2C_0/M_j$ implies $r_j\to0$. Define
\begin{equation}\label{8.2}
 w_j(x)=\frac{u_j(x_j+r_jx)-u_j(x_j)-r_j Du_j(x_j)\cdot x}{r_j\mu_j}.
\end{equation}
The rescaled domain is $(B_1-x_j)/r_j$ and contains $\overline B_{\rho_0/r_j}$ because $x_j\in B_{1/2}$ and $\rho_0=1/8$. These balls exhaust $\R^n$ as $j\to\infty$. The chain rule gives $Dw_j(x)=[Du_j(x_j+r_jx)-Du_j(x_j)]/\mu_j$. Since $\mu_j=E_j(r_j)$, the gradient has unit maximum on $\overline B_1$. For $1\le R\le\rho_0/r_j$, maximality of $r_j$ gives $E_j(r_jR)\le M_j(r_jR)^\alpha$. Together with the definition of $w_j$, these relations yield
\begin{equation}\label{8.3}
 w_j(0)=0,\quad Dw_j(0)=0,\quad \max_{\overline B_1}|Dw_j|=1,
 \quad \sup_{B_R}|Dw_j|\le R^\alpha\quad(1\le R\le\rho_0/r_j).
\end{equation}
Integrating along the segment from zero yields $|w_j(x)|\le R^{1+\alpha}$ for $x\in B_R$ and $R\ge1$ in this range.

Set $a_j=Du_j(x_j)/\mu_j$, so that $Du_j(x_j+r_jx)=\mu_j(a_j+Dw_j(x))$. For a compactly supported test function $\psi$ in the rescaled domain, use $\widetilde\psi(y)=\psi((y-x_j)/r_j)$ in the original weak equation. Since $D_y\widetilde\psi=r_j^{-1}D\psi$, $dy=r_j^n\,dx$ and $A_p(\mu_j\xi)=\mu_j^{p-1} A_p(\xi)$, we obtain
\begin{align*}
 r_j^{n-1}\mu_j^{p-1}\int A_p(a_j+Dw_j)\cdot D\psi\,dx
 &=\int A_p(Du_j)\cdot D\widetilde\psi\,dy\\
 &=r_j^n\int f_j(x_j+r_jx)\psi(x)\,dx.
\end{align*}
Dividing by the positive factor on the left gives the rescaled weak equation
\begin{equation}\label{8.4}
 -\diver A_p(a_j+Dw_j)=g_j,
 \qquad g_j(x)=\frac{r_j}{\mu_j^{p-1}}f_j(x_j+r_jx)=\frac{f_j(x_j+r_jx)}{M_j^{p-1}}.
\end{equation}
Since $\alpha(p-1)=1$ and $\mu_j=M_jr_j^\alpha$, we have $\norm{g_j}_{L^\infty}\le M_j^{-(p-1)}\to0$ on the rescaled domains.

\medskip\noindent\textit{Case I. Bounded affine background.} Suppose $a_j$ has a bounded subsequence. Pass to a further subsequence with $a_j\to a$. The functions $h_j=w_j+a_j\cdot x$ satisfy $-\Delta_ph_j=g_j$. By \eqref{8.3}, their values and gradients are uniformly bounded on every fixed ball. Applying \eqref{2.1} on nested balls gives uniform local $C^{1,\beta}$ bounds. Arzel\`a--Ascoli and diagonal extraction yield $h_j\to h$ in $C^1_{\rm loc}(\R^n)$. Uniform gradient convergence on the support of each test function and $\norm{g_j}_\infty\to0$ allow passage to the limit in the weak equation. Hence $h$ is entire $p$-harmonic. By \eqref{8.3} and boundedness of $a_j$, it satisfies $|h(x)|\le C(1+|x|^{1+\alpha})$. The hypothesis implies that $h$ is affine. Since $w_j\to w=h-a\cdot x$ in $C^1_{\rm loc}$, the function $w$ is affine and satisfies $Dw(0)=0$ and $\max_{\overline B_1}|Dw|=1$. This is impossible.

\medskip\noindent\textit{Case II. Divergent affine background.} Otherwise, pass to a subsequence with $|a_j|\to\infty$ and $a_j/|a_j|\to e$, where $e$ is a unit vector. Define
\begin{equation}\label{8.5}
 \mathcal A_j(\xi)=\frac{A_p(a_j+\xi)-A_p(a_j)}{|a_j|^{p-2}},\qquad
 L_e=I_n+(p-2)e\otimes e,\qquad b_j=g_j/|a_j|^{p-2}.
\end{equation}
Equation \eqref{8.4} becomes $-\diver\mathcal A_j(Dw_j)=b_j$, where $\norm{b_j}_{L^\infty}\to0$. For any fixed bounded ball of gradient values, differentiation gives
\[
 D\mathcal A_j(\xi)=\left(\frac{|a_j+\xi|}{|a_j|}\right)^{p-2}
 \left[I_n+(p-2)\frac{(a_j+\xi)\otimes(a_j+\xi)}{|a_j+\xi|^2}\right]\longrightarrow L_e
\]
uniformly because $p$ is fixed. For $|\xi|\le R_1$, we have
\[
 \left|\frac{|a_j+\xi|}{|a_j|}-1\right|\le R_1/|a_j|,\qquad
 \left|\frac{a_j+\xi}{|a_j+\xi|}-\frac{a_j}{|a_j|}\right|\le\frac{2R_1}{|a_j|-R_1}
\]
for $|a_j|>R_1$. Both right-hand sides tend to zero uniformly. Since $\mathcal A_j(0)=0$, the fundamental theorem of calculus gives
\[
 \mathcal A_j(\xi)-L_e\xi=\int_0^1(D\mathcal A_j(s\xi)-L_e)\xi\,ds,
\]
so the supremum over $|\xi|\le R_1$ is at most $R_1\sup_{|\zeta|\le R_1}\norm{D\mathcal A_j(\zeta)-L_e}_{\op}\to0$. Set $\mathcal R_j(\xi)=\mathcal A_j(\xi)-L_e\xi$.

To pass the gradient normalization in \eqref{8.3} to the limit, we establish uniform local H\"older estimates for $Dw_j$ by comparison with solutions of the constant-coefficient equation. Fix $R\ge2$ and take $j$ large enough that $2R\le\rho_0/r_j$ and $\norm{b_j}_\infty\le1$. By \eqref{8.3}, $|Dw_j|\le(2R)^\alpha$ on $B_{2R}$. Every ball $B_r(x_0)$ used below lies in $B_{2R}$ since $R\ge2$ and $r\le1$. On the gradient ball of radius $(2R)^\alpha$, the Lipschitz constant of $\mathcal R_j$ is some $\varepsilon_{j,R}\to0$. Fix $B_r(x_0)$ with $x_0\in B_R$ and $0<r\le1$. Write $c_j={Dw_j}_{B_r(x_0)}$ for the mean gradient. By coercive quadratic energy minimization, there exists a unique weak solution $H_j$ of $\diver(L_eDH_j)=0$ in $B_r(x_0)$ with $H_j-w_j\in W^{1,2}_0(B_r(x_0))$. Unless otherwise indicated, the following integrals are over $B_r(x_0)$. The gradient of $w_j$ and the rescaled flux and forcing are bounded on the ball. By density, the weak formulation extends to $W^{1,2}_0$, so $w_j-H_j$ is an admissible test function. Since the integral of the gradient of a zero-trace function is zero, we may subtract the constant vector $\mathcal R_j(c_j)$. Both $Dw_j$ and $c_j$ lie in the convex gradient ball. 
Test the difference of the two weak equations with $w_j-H_j$ to obtain
\begin{align*}
 \int (L_e D(w_j-H_j))\cdot D(w_j-H_j)
 &= -\int [\mathcal R_j(Dw_j)-\mathcal R_j(c_j)]\cdot D(w_j-H_j)\\
 &\quad+\int b_j(w_j-H_j).
\end{align*}
Define
\[
 \Psi_j(x_0,r)=\int_{B_r(x_0)}|Dw_j-{Dw_j}_{B_r(x_0)}|^2.
\]
The smallest eigenvalue of $L_e$ is $1$. Cauchy--Schwarz and the Poincar\'e inequality give
\begin{align*}
 \norm{D(w_j-H_j)}_2^2
 &\le \left[\varepsilon_{j,R}\Psi_j(x_0,r)^{1/2}
        + C r^{1+n/2}\norm{b_j}_\infty\right]\norm{D(w_j-H_j)}_2.
\end{align*}
If the latter norm vanishes, the estimate is immediate. Otherwise divide by that norm and square to obtain
\begin{equation}\label{8.6}
 \int_{B_r(x_0)}|D(w_j-H_j)|^2
 \le C\varepsilon_{j,R}^2\Psi_j(x_0,r)+Cr^{n+2}\norm{b_j}_\infty^2.
\end{equation}
For $0<\theta\le1/2$, use the minimizing property of the mean in $L^2$, the inequality $|a+b|^2\le2|a|^2+2|b|^2$ and \eqref{2.3}. Bound the oscillation of $DH_j$ by $\int|DH_j-c_j|^2\le2\Psi_j(x_0,r)+2\int|D(w_j-H_j)|^2$ and apply \eqref{8.6}. We obtain
\begin{align*}
 \Psi_j(x_0,\theta r)
 &\le 2\int_{B_{\theta r}(x_0)}|D(w_j-H_j)|^2
     +2\int_{B_{\theta r}(x_0)}|DH_j-{DH_j}_{B_{\theta r}(x_0)}|^2\\
 &\le2\int|D(w_j-H_j)|^2+C\theta^{n+2}\int|DH_j-{DH_j}_{B_r(x_0)}|^2\\
 &\le C(\theta^{n+2}+\varepsilon_{j,R}^2)\Psi_j(x_0,r)+Cr^{n+2}\norm{b_j}_\infty^2.
\end{align*}
The constants depend on $n,p$ but not on $j,x_0,r$.

Fix $0<\beta<1$ and choose $\theta\in(0,1/2)$ so that $C\theta^{n+2}\le\tfrac14\theta^{n+2\beta}$. Take $j$ large enough that $C\varepsilon_{j,R}^2\le\tfrac14\theta^{n+2\beta}$. Set $d_0=n+2\beta$ and $T_k=\theta^{-kd_0}\Psi_j(x_0,\theta^k)$. Apply the preceding estimate with $r=\theta^k$ to obtain
\[
 T_{k+1}\le\tfrac12 T_k+C\theta^{-d_0}\theta^{2(1-\beta)k}\le\tfrac12 T_k+C\theta^{-d_0}.
\]
Iteration of the scalar inequality yields
\[
 T_k\le 2^{-k}T_0+C\theta^{-d_0}\sum_{i=0}^{k-1}2^{-i}\le T_0+2C\theta^{-d_0}.
\]
The gradient bound on $B_{2R}$ controls $T_0$ uniformly. For $0<r\le1$, choose $k$ with $\theta^{k+1}<r\le\theta^k$. Use the mean on the larger ball as a comparison constant for the oscillation on the smaller ball to obtain
\[
 \Psi_j(x_0,r)\le \Psi_j(x_0,\theta^k)=\theta^{kd_0}T_k
 \le \theta^{-d_0}(T_0+2C\theta^{-d_0})r^{d_0}.
\]
This yields
\begin{equation}\label{8.7}
 \Psi_j(x_0,r)\le C_R r^{n+2\beta},\qquad x_0\in B_R,\ 0<r\le1.
\end{equation}
For fixed $n,p,\beta$, the constant $C_R$ and the lower bound on $j$ may depend on $R$ but are independent of $x_0,r$.

We derive gradient H\"older continuity from \eqref{8.7}. Set $v=Dw_j$ and let $v_{B_{r}(x)}$ be its mean on $B_r(x)$. Cauchy--Schwarz gives
\[
 |v_{B_{r/2}(x)}-v_{B_{r}(x)}|\le C r^{-n/2}\left(\int_{B_r(x)}|v-v_{B_{r}(x)}|^2\right)^{1/2}\le C_R r^\beta.
\]
Summing over dyadic radii and using continuity of $v$ gives
\[
 |v(x)-v_{B_{r}(x)}|\le \sum_{k=0}^{\infty}|v_{B_{2^{-k-1}r}(x)}-v_{B_{2^{-k}r}(x)}|
 \le C_Rr^\beta\sum_{k=0}^{\infty}2^{-k\beta}=\frac{C_Rr^\beta}{1-2^{-\beta}}.
\] If $x,y\in B_R$ and $0<d=|x-y|\le1/4$, then $B_d(x),B_d(y)\subset B_{2d}(x)$ (up to their boundaries). To compare the two means, put $v_*=v_{B_{2d}(x)}$. Cauchy--Schwarz gives
\begin{align*}
 |v_{B_{d}(x)}-v_*|+|v_{B_{d}(y)}-v_*|&\le 2|B_d|^{-1/2}\left(\int_{B_{2d}(x)}|v-v_*|^2\right)^{1/2}\\
 &\le C_R d^{-n/2}(2d)^{(n+2\beta)/2}\le C_R' d^\beta.
\end{align*}
In particular, $|v_{B_{d}(x)}-v_{B_{d}(y)}|\le C_R' d^\beta$. Combining the three terms gives $|v(x)-v(y)|\le C_R d^\beta$. For larger $d$, the uniform gradient bound gives the same inequality with a larger constant. Thus $[Dw_j]_{C^\beta(B_R)}\le C_R$.

Arzel\`a--Ascoli on fixed balls and diagonal extraction yield $w_j\to w$ in $C^1_{\rm loc}(\R^n)$. The fluxes $\mathcal A_j$ converge locally uniformly on bounded gradient sets, and $b_j\to0$. Passing to the limit in the weak equation gives $\diver(L_eDw)=0$ on $\R^n$. By \eqref{8.3}, $|w(x)|\le C(1+|x|^{1+\alpha})$. Since $\alpha<1$, the constant-coefficient second-derivative estimate at any $x_0$ gives
\[
 |D^2w(x_0)|\le C R^{-2}\sup_{B_R(x_0)}|w|\le C_{x_0}R^{\alpha-1}\longrightarrow0.
\]
Thus $w$ is affine. The $C^1$ convergence also gives $Dw(0)=0$ and $\max_{\overline B_1}|Dw|=1$, a contradiction.

Every sequence of affine backgrounds has a bounded subsequence or a subsequence whose norm tends to infinity. Both alternatives contradict the normalization \eqref{8.3}. Thus the endpoint seminorm is uniformly bounded for the normalized solutions in \eqref{8.1}. The value bound and \eqref{2.1} control the remaining terms of the $C^{1,\alpha}$ norm. This proves \eqref{1.3}.
\end{proof}

\paragraph{Conclusion and sharpness.} For sufficiently large $p$ depending only on $n$, Theorem~\ref{thm:1.1} with $B=1$ gives the hypothesis of Proposition~\ref{thm:8.1}. We obtain \eqref{1.3}. By \ref{C1}, every weak solution with locally bounded forcing is locally bounded. Translating and rescaling balls compactly contained in $\Omega$ gives the local regularity statement. To check sharpness, consider $u(x)=|x|^{1+1/(p-1)}$. We have
\[
 Du=(1+1/(p-1))|x|^{1/(p-1)}\frac{x}{|x|},\qquad
 A_p(Du)=(1+1/(p-1))^{p-1} x,
\]
and both fields extend continuously to zero. Thus $-\Delta_pu=-n(1+1/(p-1))^{p-1}$ in the distributional sense. Since $|Du(x)-Du(0)|=(1+1/(p-1))|x|^{1/(p-1)}$, no larger H\"older exponent is possible at zero.

\begin{corollary}[A homogeneous-equation consequence]\label{thm:8.2}
Fix $n\ge3$ and $B>0$. For sufficiently large $p$ depending on $n,B$, set $\sigma=B/(p-1)<1$. Every $p$-harmonic function is locally $C^{1,\sigma}$. On the unit ball,
\[
 \norm h_{C^{1,\sigma}(B_{1/2})}\le C_{n,p,B}\norm h_{L^\infty(B_1)}.
\]
If $\alpha_*(n,p)$ is the supremum of $\sigma\in(0,1)$ for which this estimate holds with a constant depending only on $n,p,\sigma$, then $\lim_{p\to\infty}(p-1)\alpha_*(n,p)=+\infty$.
\end{corollary}
\begin{proof}
Repeat the proof of Proposition~\ref{thm:8.1} with $\alpha=B/(p-1)\in(0,1)$ and $f_j\equiv0$. The selection of $r_j$ and the growth bound \eqref{8.3} use only $\alpha>0$. Before using $\alpha(p-1)=1$, the rescaled source in \eqref{8.4} is $r_j f_j(x_j+r_jx)/\mu_j^{p-1}$. It vanishes identically here because $f_j=0$. The rest of the compactness proof requires only $0<\alpha<1$. In the bounded-background case, apply Theorem~\ref{thm:1.1} with this $B$. In the divergent-background case, $\alpha<1$ ensures subquadratic growth of the limit. Thus $(p-1)\alpha_*(n,p)\ge B$ for sufficiently large $p$ for each fixed $B$. This proves the asserted limit. The conclusion does not exclude $\alpha_*(n,p)\to0$.
\end{proof}

\medskip
\noindent\textbf{Acknowledgments.}
Peihe Wang is supported by National Natural Science Foundation of Shandong Province (ZR2026MS0039). Hua Zhu is supported by the National Natural Science Foundation of China
(Grant Nos.~12501273 and 12661041).

\medskip
\noindent\textbf{Declaration on generative AI assistance}

Generative AI tools were used in drafting and revising the exposition and in reviewing mathematical derivations. The authors are responsible for the mathematical content of the manuscript.

\end{document}